\documentclass[12pt,a4wide]{amsart}
\usepackage{a4wide}

\usepackage{latexsym}
\usepackage{amssymb}
\usepackage{amsmath,amsfonts}

\usepackage{xcolor,xspace}

\newtheorem{theorem}{Theorem}
\newtheorem{corollary}[theorem]{Corollary}
\newtheorem{definition}[theorem]{Definition}
\newtheorem{example}[theorem]{Example}
\newtheorem{lemma}[theorem]{Lemma}
 
\newtheorem{proposition}[theorem]{Proposition}
\newtheorem{remark}[theorem]{Remark}

\newcommand{\A}{\ensuremath{\mathcal{A}\xspace}}
\newcommand{\R}{\ensuremath{\mathcal{R}\xspace}}
\newcommand{\F}{\ensuremath{\mathcal{F}\xspace}}
\newcommand{\B}{\ensuremath{\mathcal{B}\xspace}}
\newcommand{\K}{\ensuremath{\mathcal{K}\xspace}}
\newcommand{\N}{\ensuremath{\mathcal{N}\xspace}}
\newcommand{\Pp}{\ensuremath{\mathcal{P}\xspace}}
\newcommand{\V}{\ensuremath{\mathcal{V}\xspace}}

\newcommand{\defstyle}{\textbf}

\newcommand{\prefeq}{\preceq_{\tt prefix}}
\def\el{=_{\text{len}}}

\def\suc{\text{s}}
\newcommand{\one}{\mbox{$\langle\N,\suc \rangle$}}

\newcommand{\p}{\ensuremath{\mathbf p}}
\newcommand{\pf}{\ensuremath{\mathbf{pf}}}
\newcommand{\uf}{\ensuremath{\mathbf u}}
\newcommand{\pset}{\ensuremath{\mathbf P}}
\newcommand{\Fi}{\ensuremath{\mathbf{F}\xspace}}
\newcommand{\fl}{\ensuremath{\mathbf{f}\xspace}}
\newcommand{\Fp}{\ensuremath{\mathbf{F}_{\mathbf{p}}\xspace}}
\newcommand{\fp}{\ensuremath{\mathbf{f}_{\mathbf{p}}\xspace}}
\newcommand{\U}{\ensuremath{\mathbf{U}\xspace}}
\newcommand{\Up}{\ensuremath{\mathbf{U}_{\mathbf{p}}\xspace}}

\newcommand{\dom}{\ensuremath{\mathrm{dom}}}

\begin{document}

\title[Filter and Ultrafilter Extensions]{Filter and Ultrafilter Extensions  of Structures: \\ Universal~algebraic and Logical Aspects}

\author[Goranko]{Valentin Goranko} 
\address{
Department of Philosophy, Stockholm University
}  
\email{valentin.goranko@philosophy.su.se}

\date{\today}

\begin{abstract}
I define uniform liftings of the functions and relations of a structure of any (finitary) signature to the set of filters and, respectively, the set of ultrafilters over its universe.  
Thus, general constructions of {\em filter} and {\em  ultrafilter extensions} of structures are
introduced. Substructures, morphisms, congruences and products are shown to be smoothly uplifted from the structures to their filter and ultrafilter extensions and the basic universal~algebraic results about them are proved. 
Then, the power structure of $\A$ and the filter extension of $\A$ are proved to satisfy the same identities and, as a consequence, the identities valid in the filter extension of $\A$ are described in terms of those valid in $\A$. Lastly, some logical aspects of the filter and ultrafilter extensions, in particular related to monadic second-order (MSO) sets interpretations of structures, are briefly discussed. 
\end{abstract}

\maketitle

%\medskip
\textit{Keywords:} universal~algebraic structure; 
filter extension;   ultrafilter extension; \\ power structure

\bigskip
\begin{quote}
\textit{Dedicated to Rob Goldblatt, with appreciation for all that I have learned from his works over the years.}

\end{quote}
\bigskip

%%%%%%%%%%%%%%%%%%%%%%
\section{Introduction}
%%%%%%%%%%%%%%%%%%%%%%

    The aim of this paper\footnote{The work presented here started about 30 years ago, initially presented in a technical report in 1997, and it has evolved quite slowly over the years since then. This paper is a substantially revised and extended version of the follow-up technical report \cite{Gor07}.}
     is to introduce uniform and natural -- 
     at least from universal~algebraic viewpoint -- constructions of 
\emph{filter and ultrafilter extensions} of an arbitrary structure (in the sense of a model for first-order logic), that is, a non-empty set endowed with families of functions and relations of finite arities. 
 These extensions lift the signature operations and relations in the underlying structure to operations and relations on the set of filters, respectively ultrafilters, of that structure.
 
{Ultrafilter extensions}, or related constructions of completions of structures,  
have been introduced and studied for various specific mathematical structures. Important
classical examples include: 

--  the Stone representation for Boolean algebras, later
extended by J\'onsson and Tarski in \cite{JoT51} to Boolean
algebras with operators; 

-- the Stone-{\v C}ech's compactification of topological spaces (1937) and the related  more general Wallman compactification (1938) (see e.g.  \cite{Eng77});  

-- Dedekind-MacNeille completions of lattices and orders \cite{MacNeille}, 
\cite{GehrkeHardingVenema2005};

Since the 1970s ultrafilter extensions of binary relational structures have played an  important role in model theory of modal  and other non-classical logics.  
They are at the core of the \emph{duality between algebraic and relational semantics}  \cite{Ben79Canonical,Ben84,Fin75,Gol76,Gor90,GorOtto06}.  
The construction of ultrafilter extensions of arbitrary relational structures introduced here is a natural generalization of the ones mentioned above.  The algebraic core of that construction has essentially been introduced and studied by Goldblatt in \cite{gold:vari89}, called there ``canonical extension" and particular cases of some of the results in the present paper have been proved there and in subsequent works, including \cite{Goldblatt1995,GehrkeHardingVenema2005,GehrkeP08}.

Another, related line of research leading up to the present study,  explores general constructions of uniform liftings of the operations in a given algebraic structure to the power set of its domain. Such `power-lifting' constructions originated from works of Frobenius in group theory, where the lifting of the group operations led to a study of ``\emph{calculus of complexes}".  In a more general algebraic context, several versions of the resulting `power-lifting structures' were later explored 
under various names: 
\emph{complex algebras} \cite{Gautam57};   
\emph{power algebras} in \cite{shafaat1974varieties};  
{\em globals}, or {\em complex structures} in \cite{GratzerWhitney84}, \cite{GratzerLakser88};  
{\em algebras of complexes} or \emph{complex algebras} in \cite{gold:vari89} 
(where $n+1$-ary relations are lifted to $n$-ary operations in the power structure, 
thus different from Gautam's complex algebras in  \cite{Gautam57}); 
{\em power structures}  in \cite{Bri93}; 
and, in the case of lifting Boolean algebras,   {\em hyperboolean algebras} in  \cite{GorVak:hype99}. The essential differences between these power-lifting constructions are based on whether operations or relations from the basic structure are lifted to operations or relations in the  power structure, whether the naturally defined Boolean set operations in the power-set structure are added to the signature or not, and also whether the empty set is included or not in the domain of the lifted structure (which makes a difference to the identities satisfied in the latter).

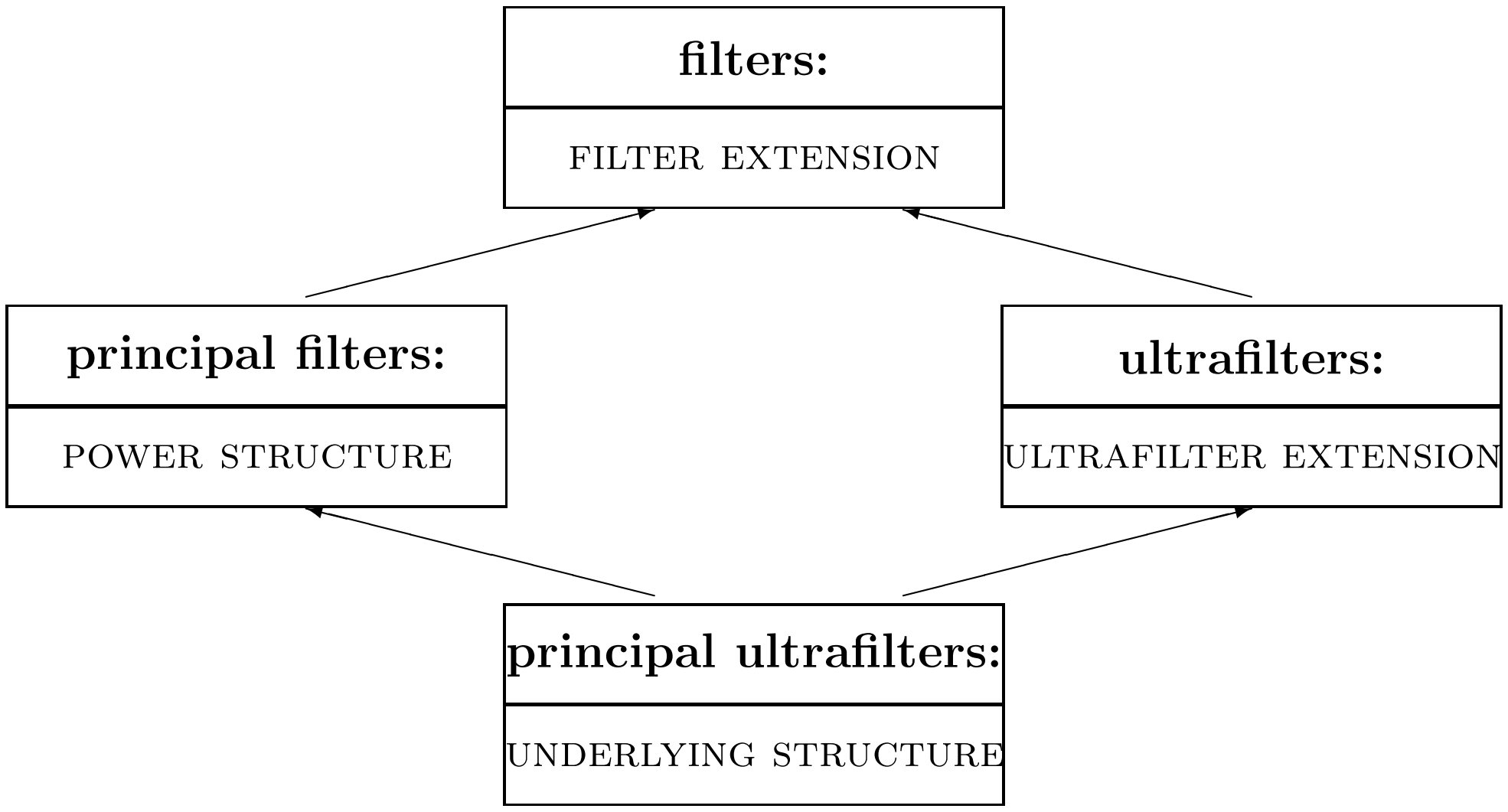
\begin{figure}[htb]
\setlength{\unitlength}{8.6mm}

\begin{center}

\begin{picture}(14,8)

\put(4.5,7){\framebox(5.0,1){\bf filters:}}
\put(4.5,6){\framebox(5.0,1){\sc \small filter extension}}

\put(-0.5,4){\framebox(5.0,1){\bf principal filters:}}
\put(-0.5,3){\framebox(5.0,1){\sc \small  power structure}}

\put(9.5,4){\framebox(5.0,1){\bf ultrafilters:}}
\put(9.5,3){\framebox(5.0,1){\sc \small  ultrafilter extension}}

\put(4.5,1){\framebox(5.0,1){\bf principal ultrafilters:}}
\put(4.5,0){\framebox(5.0,1){\sc \small  underlying structure}}

\put(6,2.1){\vector(-4,1){3.5}}
\put(8.5,2.1){\vector(4,1){3.5}}
\put(2.5,5.1){\vector(4,1){3.5}}
\put(12,5.1){\vector(-4,1){3.5}}

\end{picture}
\end{center}
\caption{The big picture.}
\label{fig1} 
\end{figure}

 Some features of ultrafilter extensions of structures -- in particular, extending the construction of ultrafilter extensions to functions -- raise some problems and questions (discussed in Section \ref{subsec:Filter and ultrafilter extensions of functions}).  A natural solution to these was suggested the introduction of a larger, {\em filter extension} of a structure, whose domain is the set of all (proper) set-theoretic filters in the power set of the underlying structure. 
 In some sense the filter extension now seems the more natural one, and that has partly shifted the focus of this paper towards filter extensions.  
In particular, the filter extension naturally extends both ultrafilter extensions and the notion of a 
power structure /  complex algebra, as the latter is isomorphically embeddable in the filter extension as the substructure of the principal filters of the filter extension.
 Thus, eventually the unifying scheme depicted in Figure \ref{fig1} emerges in the focus of the present paper, where the arrows indicate isomorphic embeddings. 

%\medskip
%\medskip

For some discussion of closely related work on ultrafilter extensions, see 
Section \ref{subsec:related}. 
I also briefly mention here some links of the present work to other important and more recent research lines, including \emph{team semantics}  
\cite{Hodges97,Vaananen2007} and 
 \emph{inquisitive semantics} \cite{Ciardelli:18book}. 
Such links relate, in particular, to the use of set liftings in the context of semantics of modal logics, discussed in \cite{VanBenthem2024}. 
These will not be discussed here but will be left to further exploration. 

In this paper I focus almost exclusively on
the general universal~algebraic properties of filter and ultrafilter
extensions and, in order to keep the text within a reasonable length, only briefly discuss 
some universal~logical properties and do not discuss possible
applications to particular mathematical  or other structures. 
Thus, the technical results mentioned above can also be
viewed as a collective evidence for the natural algebraic nature 
and robustness of the constructions introduced here and, therefore, 
as a (platonic) justification of their study, at least from
universal~algebraic perspective.

%\medskip
\textbf{Outline of the structure and content of the paper.}  
After the preliminary section \ref{sec:prel}, Section \ref{sec:funrel} introduces 
filter and ultrafilter extensions
of relations and functions and proves some basic facts about them.  It  
also discusses the above-mentioned problem with ultrafilter extensions
of functions. Then, Section \ref{sec:extstr} introduces, for any structure $\A$, 
the filter extension ${\Fi}(\A)$, ultrafilter extension 
${\U}(\A)$ and principal~filter extension ${\Fp}(\A)$. The structure  $\A$ is shown to be 
{\em canonically} 
isomorphically embedded in each of
these extensions through the substructure based on the set of
principal ultrafilters on $\A$.  
Also, ${\Fp}(\A)$ is shown to be
isomorphic to the power structure of $\A$ based on the set of
non-empty subsets of $\A$.  In Section \ref{sec:homsub}, filter and ultrafilter
extensions of mappings between structures are introduced and it is
shown that each of these constructions preserves the
property of a mapping to be a homomorphism (resp.  injective,
surjective, strong, bounded homomorphism, isomorphic embedding,
isomorphism).  Moreover, these extensions commute with the respective
canonical embeddings.  In particular, the filter (resp.
principal~filter, ultrafilter) extension of a substructure of a
structure is isomorphic to a substructure of the filter (resp.
principal~filter, ultrafilter) extension of the structure.  In
Section \ref{sec:cong}, filter and ultrafilter extensions of congruences in
structures are introduced and it is proved that the filter (resp.
principal~filter, ultrafilter) extension of a quotient~structure of a
structure a over given congruence is isomorphic to the quotient of the
filter (resp.  principal~filter, ultrafilter) extension of the
structure over the respective extension of the congruence.  In Section \ref{sec:prod}, filter and ultrafilter extensions of direct products of structures
are investigated, and the filter (resp.  principal~filter,
ultrafilter) extension of a product of structures is proved to be
homomorphically mapped onto the product of the respective extensions
of the factors.  Moreover, for filter and principal~filter
extensions these homomorphisms are shown to be retractions and hence
strong homomorphisms.  In Section  \ref{subsec:ident}, identities in filter
extensions are considered and the main result here is that the filter and the
principal~filter extension of any structure satisfy the same
identities.  As corollaries, applying results from \cite{GratzerWhitney84} and
\cite{GratzerLakser88} about power structures, I  give a necessary and
sufficient condition for a variety of structures to be closed under filter
extensions and describe the identities in the filter extension of a
structure in terms of those satisfied by the structure.
Then, Section \ref{subsec:logic} briefly explores some logical aspects of the filter and ultrafilter extensions and of power structures related to logical interpretations of structures. 
The paper ends with some brief concluding remarks in Section \ref{sec:concluding}.

\section{Preliminaries}
\label{sec:prel}

Most of the classical texts in universal algebra (e.g. \cite{%Coh65,
Gra88,BuS81})
 deal with purely algebraic systems only (with no relations in the signature), so here I  provide a brief compendium of definitions of basic universal~algebraic notions and
constructions applicable to arbitrary structures in order to fix the
notation and terminology, which are closer e.g. to  \cite{Mal70}.
The reader is assumed to have some knowledge on the basic properties of filters and
ultrafilters, for which either of \cite{BeS69} and \cite{Ekl77} would be a
more than sufficient reference.

%\medskip
    Given a set $A$, ${\pset}(A)$ will denote the set of subsets
of $A$ and ${\pset}^{+}(A) = {\pset}(A)\backslash
\{\emptyset \}$.  If $n$ is a positive integer, $[n]$ will denote
the set $\{1,\ldots ,n\}$. 
$\mathcal{N}$ will denote the set of all non-negative integers. 
A \defstyle{filter on $A$} is a non-empty family $\mathcal{F} \subseteq {\pset}(A)$ which is closed under supersets and under taking intersections. The filter $\mathcal{F}$ is: 

\begin{itemize}
\item 
 \defstyle{proper}, if it does not contain $\emptyset$; equivalently, if $\mathcal{F} \neq  {\pset}(A)$.  

\item 
 \defstyle{principal}, if  $\mathcal{F} = \{ Y  :  X \subseteq Y \}$ for some $X \in  {\pset}(A)$. 
\\ 
 Then, $\mathcal{F}$ is said to be \defstyle{generated by the set $X$} and denoted by ${\fl}_{A}[X]$.  
 
\item  
an \defstyle{ultrafilter}, if it is a maximal (by inclusion) proper filter. \\ 
Equivalently, $\mathcal{F}$ is an ultrafilter iff for every $X \in  {\pset}(A)$, either $X \in \mathcal{F}$ or $A \setminus X \in \mathcal{F}$, but not both.  

\item  
a \defstyle{principal ultrafilter}, when it is both a principal filter and an ultrafilter. 
\\ 
Thus, every principal ultrafilter is generated by a singleton set $\{x\}$ and will be denoted by ${\uf}_{A}[x]$.

\item  a \defstyle{free ultrafilter}, if it is an ultrafilter, but not a principal one.  

\end{itemize}

When the basic set A is fixed by the context, the index may be
omitted. I also denote:

--  the set of all filters on $A$ by ${\Fi}^*(A)$;  

-- the subset of all \emph{proper} filters on $A$ by ${\Fi}(A)$; 

-- the set of all principal filters on $A$ by ${\Fi^*_{p}}(A)$;  

-- the subset of all \emph{proper} principal ffilters on $A$ by ${\Fi}_{\p}(A)$; 

-- the set of all ultrafilters on $A$ by ${\U}(A)$;

-- the set of all principal ultrafilters on $A$ by ${\Up}(A)$. 

\medskip
    A \defstyle{signature} is an ordered triple $(\R,\F,\mu)$
where $\R$ and $\F$ are disjoint sets and $\mu $ is a
function from $\R\cup \F $ to $\N$.  $\F$ is
the set of \defstyle{functional symbols}; $\R$ is the set of 
 \defstyle{relational symbols;} $\mu $ is the \defstyle{arity} function. 
 If $q\in \R$ (resp.,  $q\in \F$) and $\mu (q)=n$ then $q$ is called
an $n$\defstyle{-ary relational symbol} (resp.,  an $n$\defstyle{-ary functional
symbol}).  Function symbols with arity 0 are called 
 \defstyle{constant symbols}.  
I only consider \emph{finitary} signatures, i.e., with
functions and relations of finite arities.
When $\R=\emptyset$, $\sigma $ is a \defstyle{functional
signature}; when $\F=\emptyset$, $\sigma $ is a 
\defstyle{relational signature}.

  A  \defstyle{structure of signature $\sigma =(\R,\F,\mu)$} 
is an ordered triple $\A =<A,\sigma ,\nu >$ where A is a
non-empty set, called \defstyle{universe} (or \defstyle{domain}) of $\A$,
denoted also by $\dom(\A)$ 
and $\nu $ is a mapping from $\R \cup \F$ 
to the set of functions and relations in A which
associates with every $R\in \R$ an $\mu (R)$-ary relation $\nu
^{\A }(R)$ in A and with every $F\in \F$ an $\mu (F)$-ary
function $\nu ^{\A }(F)$ in A.  The mapping $\nu $ is called an 
\defstyle{interpretation} of $\sigma $ in A.  The interpretations 
of the symbols from the signature by $\nu $
are called the \defstyle{basic functions and
relations} of the structure. 
Constants are treated as functions of arity 0. 
The \defstyle{cardinality of $\A$} is defined as the cardinality of its universe. 
Henceforth, I will write $q^\A $
instead of $\nu _{\A }(q)$.
 \defstyle{Terms} of the signature $\sigma $ over a fixed  infinite set of
variables $\{v_{1},v_{2},\ldots \}$, disjoint with $\F$ and $\R$, are defined as expected, starting with constant symbols and variables and applying recursively function symbols to already constructed terms. 

\medskip
    Hereafter an arbitrary signature $\sigma =(\R,\F,\mu)$ is fixed.

\subsection{Morphisms}

    Let $\A =<A,\sigma ,\nu _{A}>$ and $\B=<B,\sigma ,\nu _{B}>$ be structures of the signature $\sigma$.
A mapping $\varphi : A \rightarrow B$ is called:
\begin{itemize}
\itemsep = 2pt
\item a \defstyle{homomorphism}, if

i) for every $n$-ary $F\in \F$ and $a_{1},\ldots,a_{n}\in A$,
\[
\varphi (F^\A (a_{1},\ldots,a_{n})) = F^\B(\varphi (a_{1}),\ldots,\varphi (a_{n}))\]
and

ii) for every $n$-ary  $R\in \R$ and
$a_{1},\ldots ,a_{n}\in A$,
\[ R^\A (a_{1},\ldots ,a_{n}) \ \mbox{implies} \
R^\B(\varphi (a_{1}),\ldots ,\varphi (a_{n})).\]

\item a \defstyle{ strong homomorphism}, if it is a homomorphism
satisfying the additional condition:

\smallskip
\noindent
For every $n$-ary $R\in \R$ and
$b_{1},...,b_{n}$ in the image $\varphi [A]$ of $A$,
if $R^{\B}(b_{1},...,b_{n})$ then
there exist $a_{1},...,a_{n}\in A$ such that
$R^{\A }(a_{1},...,a_{n})$ and
$\varphi (a_{i})=b_{i}$,  for $i=1,...,n$.

\item a \defstyle{bounded homomorphism}\footnote{ The notion of bounded homomorphism, although not so popular in universal algebra, 
is well-known in modal logic where it is the usual bounded morphism (aka, p-morphism) between Kripke frames (with a single binary relation in the structure).  It is also important in computer science, as a special case of {\em  bisimulation} between transition systems.}, 
if it is a stronger version of strong homomorphism, viz.:

\smallskip
\noindent 
For every $n$-ary $R\in \R$, \  $a\in A$ and
$b_{1},\ldots ,b_{n}\in \varphi [A]$ if
$R^{\B}(b_{1},\ldots ,b_{n})$ and
$b_{j}=\varphi (a)$ for some $j\in [n]$, then there exist
$a_{1},\ldots ,a_{n}\in A$, such that $a_{j}=a, R^\A (a_{1},\ldots ,a_{n})$ and $\varphi (a_{i})=b_{i}$, for $i=1,\ldots,n$.

\item an \defstyle{isomorphic embedding} is an injective strong
homomorphism.

\item an \defstyle{isomorphism} is a bijective strong homomorphism
(equivalently, surjective isomorphic embedding).

\end{itemize}

When $\varphi $ is an isomorphic embedding, ``strong" and
``bounded" mean the same, viz.: for every $n$-ary $R\in \R$
and $a_{1},\ldots ,a_{n}\in A$, $R^\A (a_{1},\ldots,a_{n})$ iff $R^\B(\varphi (a_{1}),\ldots ,\varphi (a_{n}))$.
    If $\sigma $ is a functional signature (but not in general), 
every homomorphism is vacuously strong, hence every bijective homomorphism is
an isomorphism.

\subsection{Substructures}

    Let $\A  = <A,\sigma ,\nu >$ be a structure and $A'\subseteq A$, $A'\neq \emptyset$.  $A'$ is \defstyle{ closed in} $\A$ if
$A'$ is closed under all basic functions of $\A$ i.e.  for every
$n$-ary $F\in \F$, if $a_{1},\ldots ,a_{n}\in A'$ then $F^\A (a_{1},\ldots ,a_{n})\in A'$.

    Let $A'$ be closed in $\A$.  Then the structure $\A '=<A',\sigma ,\nu '>$, where $\nu '$ interprets all symbols from the
signature with the restrictions of their interpretations in $\A$, is
called a \defstyle{substructure of} $\A$.

    Clearly, if the signature is relational then every non-empty
subset of the universe of the structure is a universe of a
substructure.

\subsection{Congruences and quotient~structures}

    Let $\A =<A,\sigma ,\nu >$ and let $F$  be an 
    $n$-ary function  in $\A$
      A binary relation $\rho $ in
$\dom(\A)$ is \defstyle{stable with respect to  $F$} 
if for every two $n$-tuples
$a_{1},\ldots ,a_{n}$ and $b_{1},\ldots ,b_{n}$ in $\A$,
$$a_{1}\rho b_{1},\ldots ,a_{n}\rho b_{n}  \ \hbox{implies} \ F^{\A }(a_{1},\ldots ,a_{n})~\rho ~F^{\A }(b_{1},\ldots ,b_{n}).$$

%\smallskip
 $\rho $ is \defstyle{stable} in $\A$ if it is stable with
respect to every basic function of $\A$.

\smallskip
A \defstyle{congruence} in $\A$ is every stable in $\A$
equivalence relation.

\smallskip
Given a  congruence $\theta $ in $\A$,  the 
    \defstyle{quotient~structure $\A /\theta ~=~<A/\theta ,\sigma ,\nu_{\theta }>$  of $\A$ modulo the congruence 
    $\theta$} is defined as follows:

i)   for every $n$-ary $F\in \F$ and $a_{1}/\theta,\ldots ,a_{n}/\theta  \in  A/\theta $,
\[F^{\A /\theta }(a_{1}/\theta ,\ldots,a_{n}/\theta ) := F^{\A }(a_{1},\ldots,a_{n})/\theta, \]

ii) for every n-ary $R\in \R$ and
$a_{1}/\theta ,\ldots ,a_{n}/\theta  \in  A/\theta $,
\[R^{\A /\theta }(a_{1}/\theta ,\ldots ,a_{n}/\theta )\ \mbox{if}
\ R^\A (b_{1},\ldots ,b_{n}) \ \mbox{for some} \ b_{1}\in a_{1}/\theta ,\ldots, b_{n}\in a_{n}/\theta.\]
Thus, the quotient relation is the image of \(R^A\)  under the canonical map \(A^{n}\to(A/\theta)^n\).

Checking the correctness of the definition for functions, i.e., its independence from the choice of representatives of the quotient-elements, is a routine task.

\medskip
Two folklore observations:

\begin{itemize}
\item The canonical mapping $\eta _{\theta }:\A  \rightarrow \A /\theta $, given by $\eta _{\theta }(a) = a/\theta $ is a
strong surjective homomorphism.

\smallskip
\item (\defstyle{Homomorphism theorem}) For every homomorphism $\varphi : \A ~\rightarrow ~\B$ the kernel equivalence 
$\theta_{\varphi}$ (defined as $a \theta_{\varphi} b$ iff 
$\varphi(a) = \varphi(b)$) 
is a congruence in $\A$ called the \defstyle{ kernel
congruence of} $\varphi$, and the mapping $\tau~:~\A /\theta_{\varphi } \rightarrow \B$,  
defined by $\tau(a/\theta_{\varphi }) = \varphi (a)$ is 
an injective homomorphism such that
$\tau\circ \eta _{\theta _{\varphi }}=\varphi $.  
Moreover, if $\varphi$ is a strong surjective homomorphism then $\tau$ is an isomorphism.
\end{itemize}

    Thus, the strongly homomorphic images of a structure $\A$
coincide (up to isomorphism) with the quotient~structures of
$\A$, which, in turn, correspond to 
the congruences in $\A$.

\subsection{Cartesian products}

    Let $\mathfrak{F} =  \left\{ \A _{i}=<A_{i},\sigma ,\nu _{i}>\right\}_{i\in I}$ be a family of structures of $\sigma $.  
    The \defstyle{ direct} (or \defstyle{cartesian}) \defstyle{ product of} $\mathfrak{F}$ is the
structure
\[
    \A  = \prod_{i\in I} \A _{i} = \left< \prod_{i\in I} A_{i},\sigma ,\nu \right>,
\]

where $\nu $ interprets $\sigma $ coordinate-wise:
\[
F^{\A }(a_{1},\ldots,a_{n})(i) = F^{\A _{i}}(a_{1}(i),\ldots,a_{n}(i)) \mbox{ for every } i\in I;
\]
and
\[
R^{\A }(a_{1},\ldots,a_{n}) \ \mbox{iff} \ R^{\A _{i}}(a_{1}(i),\ldots,a_{n}(i)) \ \mbox{for every } i\in I.
\]

    The coordinate functions $\pi _{j} : \prod_{i\in I} \A _{i} \rightarrow \A _{j}$ defined by $\pi _{j}(a) = a_{j}$
are called \defstyle{projections} of $\prod_{i\in I} \A _{i}$.
They are homomorphisms, but not (in general) strong homomorphisms.

\section{Filter and ultrafilter extensions of relations and functions}
\label{sec:funrel}

\subsection{Filter and ultrafilter extensions of relations}

    Let A be a non-empty set and $R\subseteq A^{n+1}$ for some $n\in
\N$.  We define operations of arity $n$, $\langle R \rangle _{i}$ in ${\pset}(A)$, 
for each $i\in [n+1]$, as follows:
\begin{equation}
\langle R \rangle _{i}(X_{1},..,X_{i-1},X_{i+1},..,X_{n+1})~=~
\label{(1)}
\end{equation}
\[
    \{x\in A  :  \exists x_{1}\ldots \exists x_{i-1} \exists x_{i+1} \ldots \exists x_{n+1}\, 
 R(x_{1},..,x_{i-1},x,x_{i+1},..,x_{n+1}) \}. 
\]

Note that $\langle R \rangle _{i}$ is a monotone operation on each of its
arguments.

\medskip
We now define $(n+1)$-ary relations $ R_{i}$, for $i\in [n+1]$, in ${\Fi}(A)$ as follows. 

\begin{equation}
R_{i}(\phi_{1},\ldots
,\phi_{n+1})  \mbox{ holds iff  for each } \ j\in [n+1]\setminus\{i\} \ \mbox{and} \ X_{j}\in \phi_{j},
\label{(2)}
\end{equation}
\[
\langle R \rangle _{i}(X_{1},..,X_{i-1},X_{i+1},..,X_{n+1}) \in  \phi_{i}.
\]

    Finally, we define an $n+1$-ary relation ${\fl}(R)$ in
${\Fi}(A)$ as follows:
\[
{\fl}(R)(\phi_{1},\ldots,\phi_{n+1}) \ \hbox{  iff }\ R_{1}(\phi_{1},\ldots,\phi_{n+1}) \&\ldots
\& R_{n+1}(\phi_{1},\ldots,\phi_{n+1}),
\]
\[
\mbox{i.e.,}\ {\fl}(R) = R_{1}\cap \ldots \cap R_{n+1}.
\]

\begin{definition}

    ${\fl}(R)$ is the 
    \defstyle{filter extension of the relation} $R$  in ${\Fi}(A)$.
\end{definition}

Note that if $R$ is a unary relation on $A$, i.e.  a subset
of $A$, then (\ref{(1)}) gives $\langle R \rangle _{1} = \{x\in A   :  Rx\} = R$,
hence (\ref{(2)}) vacuously yields $R_{1}(\phi )$ iff $R \in \phi $.
Thus ${\fl}(R) = \{\phi \  : \ R~\in ~\phi \}$.
Also, note that if $R$ is the equality = in A, then $\langle = \rangle _{1}(X) = \langle = \rangle _{2}(X) = X$, 
    hence $=_{1}(\phi_{1},\phi_{2})$ iff 
    $=_{2}(\phi_{1},\phi_{2})$ iff $\phi_{1}=\phi_{2}$.  
    Thus, 
${\fl}(=)$ is the equality in ${\Fi}(A)$.

\begin{proposition} \label{1.1}
~
\begin{enumerate}
\item
If $\phi_{1},...,\phi_{n+1}$ are proper principal filters, $\phi_{i}={\fl}[X_{i}]$, then
\[
{\fl}(R)(\phi_{1},... ,\phi_{n+1})  \mbox{ iff } X_{i}\! \subseteq\! \langle R \rangle _{i}(X_{1},..,X_{i-1},X_{i+1},..,X_{n+1}) \mbox{ for each } i\in\! [n+1].
\]
\item If $\phi_{1},... ,\phi_{n+1}$ are principal
ultrafilters, $\phi_{i} = {\uf}_{A}[x_{i}]$, then
\[{\fl}(R)(\phi_{1},... ,\phi_{n+1}) \ \mbox{\rm iff} \ R(x_{1},...,x_{n+1}). \]

\end{enumerate}
\end{proposition}

%\medskip
\begin{proof}
Straightforward from the definition.
\end{proof}

\begin{proposition} \label{1.2}
     For any $R\subseteq A^{n+1}, \ 
     {\fl}(R) = R_{1} = ... = R_{n+1}$ on ${\U}(A)$.
\end{proposition}

\begin{proof}
Let $\phi_{1},... ,\phi_{n+1} \in  {\U}(A)$ and $R_{1}(\phi_{1},...,\phi_{n+1})$. Suppose 
 $R_{i}(\phi_{1},... ,\phi_{n+1})$ does not hold for some $i\neq 1$.
Without loss of generality 
we can assume $i=n+1$.  
Thus, for some $X_{1}\in \phi_{1},\ldots ,X_{n}\in \phi_{n}, \ \langle R \rangle _{n+1}~(X_{1},\ldots,X_{n})~\not\in ~\phi_{n+1}$ and hence
$(A\setminus \langle R \rangle _{n+1}(X_{1},..,X_{n}))~\in~\phi_{n+1}$.  

Therefore 
$Y = \langle R \rangle _{1}(X_{2},..,X_{n},(A \setminus \langle R \rangle _{n+1}(X_{1},\ldots,X_{n})))$
belongs to $\phi_{1}$, hence $X_{1}\cap Y \neq \emptyset $.  
Let $x \in X_{1}\cap $Y.  Then for some $x_{2}\in X_{2},\ldots ,x_{n}\in X_{n}$, 
and $x_{n+1}~\in (A \setminus \langle R \rangle _{n+1}(X_{1},\ldots,X_{n}))$ we have that 
$R(x,x_{2},\ldots ,x_{n+1})$ holds.  Therefore, by definition, 
$x_{n+1}\in \langle R \rangle _{n+1}(X_{1},\ldots ,X_{n})$ --- a contradiction.
\end{proof}

%\medskip
\begin{definition}
\label{def:UFErelations}
    ${\fl}(R)$ restricted to ${\U}(A)$ 
is the \defstyle{ultrafilter extension of the relation $R$
in} ${\U}(A)$, denoted ${\uf}(R)$.
\end{definition}

Thus, ${\uf}(R) = R_{1} = \ldots = R_{n+1}$.

\subsection{Filter and ultrafilter extensions of functions}
\label{subsec:Filter and ultrafilter extensions of functions} 

    Let $F: A^{n}\rightarrow A$ be a function and $R_{F}\subseteq
A^{n+1}$ be the graph of F.  We define an $n$-ary function 
${\fl}(F)$ in ${\Fi}(A)$ as follows:
\begin{equation}
{\fl}(F)(\phi _{1},\ldots,\phi_{n}) = 
\label{(4)}
\end{equation}
$$
\{X\subseteq A  :   F[X_{1},\ldots,X_{n}] \subseteq  X\hbox{ for some }X_{1}\in \phi_{1},\ldots,X_{n}\in \phi_{n}\},
$$
where
$$
F[X_{1},\ldots ,X_{n}] = \{F(x_{1},\ldots ,x_{n})  :  x_{1}\in X_{1},\ldots ,x_{n}\in X_{n}\}.
$$

Note that $F[X_{1},\ldots,X_{n}]$ is monotone on each argument.

In the special case of a constant \(c\) treated as a function of arity \(0\), 
 both the  filter and the ultrafilter extension are naturally defined as the
principal ultrafilter generated by \(c\), namely
\(
  \fl(c)= \uf_A[c] =\{X\subseteq A:c\in X\}.
\)

\begin{proposition} \label{1.3}
${\fl}(F)(\phi_{1},\ldots ,\phi_{n})$ is a filter on A.
\end{proposition}

\medskip
\begin{proof}
~
\begin{enumerate}
\itemsep = 1pt 
\item $ F[A,\ldots ,A] \subseteq  A$, hence
$A \in  {\fl}(F)(\phi _{1},\ldots ,\phi_{n})$.
\item $\emptyset  \not\in  
{\fl}(F)(\phi _{1},\ldots ,\phi_{n})$, 
as $F[X_{1},\ldots,X_{n}]\! =\! \emptyset $ 
iff $X_{i}\! =\! \emptyset $ for some $i\in [n]$.
\item If $X \in  {\fl}(F)(\phi _{1},\ldots,\phi_{n})$ and $X \subseteq  Y \subseteq  A$ 
%\\
then $Y \in  {\fl}(F)(\phi _{1},\ldots,\phi_{n})$.

\item If $X',X''\in  {\fl}(F)(\phi_{1},\ldots,\phi_{n})$, and \\ 
$F[X'_{1},\ldots ,X'_{n}] \subseteq  X', \ F[X''_{1},\ldots ,X''_{n}] \subseteq  X''$
for $X'_{i},X''_{i} \in \phi_{i}$,  then \\ 
$X'_{i}\cap X''_{i} \in \phi_{i}$ for all
$i\in [n]$ and $F[X'_{1}\cap X''_{1}, \ldots, X'_{n}\cap X''_{n} \subseteq X'\cap X'']$ due
to monotonicity, hence $X'\cap X''\in {\fl}(F)(\phi_{1},\ldots,\phi_{n})$.
\end{enumerate}
\end{proof}
Thus, definition (\ref{(4)})  is correct.

%\medskip
    \begin{definition} ${\fl}(F)$ is the \defstyle{filter extension
of the function} $F$ \defstyle{ in} ${\Fi}(A)$.
\end{definition}

%\medskip
\begin{remark}
    There are two different
rules for evaluation of a composition of functions: from outside
inwards (corresponding to the computational rule known as ``call by
name") and from inside outwards (corresponding to ``call by value").
For deterministic functions these two rules yield the
same result.  Applied to multi-valued (or partial) functions, however,
they act differently.  Thus, when one defines a ``power
function" of a given function, i.e., a function defined on tuples of
subsets of the domain, the evaluation from outside inwards yields the
following:
$$
F[G_{1}[X_{1},\ldots,X_{n}],\ldots,G_{m}[X_{1},\ldots,X_{n}]] =
$$
$$
\{F(y_{1},\ldots,y_{m}): y_{i}\in G_{i}[X_{1},\ldots,X_{n}], i\in [m]\},
$$

while the evaluation from inside outwards yields
$$
F[G_{1}[X_{1},\ldots,X_{n}],\ldots,G_{m}[X_{1},\ldots,X_{n}]] =
$$
$$
\{F(G_{1}(x_{1},\ldots,x_{n}),\ldots,G_{m}(x_{1},\ldots,x_{n})): x_{j}\in X_{j}, j\in [n]\}.
$$
One can easily see that, in general, these two rules generate
different versions of a ``power function". In particular,
the composition of power functions, according to the latter rule, is
equal to the power function of the composition, whereas this is not
the case with the former rule. Nevertheless, for good reasons, the
former rule is the one commonly accepted in power structures (see 
\cite{Bri93,GratzerLakser88}) and that causes some peculiarities in their
algebraic theory. I, too, adopt the same rule for computation of a
composition. Thus, if
$H(x_{1},\ldots,x_{n}) = F(G_{1}(x_{1},\ldots,x_{n}),\ldots,G_{m}(x_{1},\ldots,x_{n}))$,
then, by certain abuse of notation, $H(X_{1},\ldots ,X_{n})$ will
be an abbreviation for

\noindent $F[G_{1}[X_{1},\ldots ,X_{n}],\ldots,G_{m}[X_{1},\ldots ,X_{n}]]$.
\end{remark}

This choice has to be made once again when we consider filter
extensions of functions and their composition. For instance, given
a binary function $F$, its filter extension applied to two
equal arguments yields
$$
    {\fl}(F)(\phi,\phi ) = \{Y: F[X_{1},X_{2}]\subseteq Y\hbox{ for some }X_{1},X_{2}\in \phi \}, $$
    while the filter extension of the unary function $G$,
defined by $G(x)=F(x,x)$, gives ${\fl}(G)(\phi) = \{Y: F[X,X]\subseteq Y$ for some $X\in \phi \}$.  Fortunately, both
functions turn out to be the same, which is generalized in the
following. 

\begin{proposition} \label{1.4}
The filter extension of a composition of
functions  is equal to the composition of their filter extensions.
\end{proposition}

    \begin{proof} 
    Let $F$ be an $m$-ary function and $G_{1},\ldots
,G_{m}$ be $n$-ary functions in a set A.  Let $H$ be the composition
of $F$ with $G_{1},\ldots ,G_{m}$.  We have to show that for
every $\phi_{1},\ldots ,\phi_{n}\in {\Fi}(A)$,
$$
{\fl}(H)(\phi_{1},\ldots,\phi_{n}) = {\fl}(F)(\fl(G_{1})(\phi_{1},\ldots,\phi_{n}),\ldots,{\fl}(G_{m})(\phi_{1},\ldots,\phi_{n})).
$$
Indeed,
$ {\fl}(F)({\fl}(G_{1})(\phi_{1},\ldots,\phi_{n}),\ldots,{\fl}(G_{m})(\phi_{1},\ldots,\phi_{n})) =$

\noindent $\{Y\subseteq A  :  F[Y_{1},\ldots ,Y_{m}] \subseteq Y \
\mbox{for
some} \ Y_{i}\in {\fl}(G_{i})(\phi_{1},\ldots ,\phi_{n}), i\in [m]\}$ = 

\noindent 
$ \{Y\!\subseteq\! A\!  : \!
F[G_{1}[X^{1}_{1},..,X^{1}_{n}],..,G_{m}[X^{m}_{1},..,X^{m}_{n}]]\!\subseteq\!
Y \mbox{ for } X^{i}_{j}\in \phi_{j}, j\!\in\! [n], i\!\in\! [m]\!\}$
\\ 
=
(taking $X_{j} = X^{1}_{j}\cap \ldots \cap X^{m}_{j}, j\in [n]$)

\noindent $\{Y\subseteq A  : 
F[G_{1}[X_{1},..,X_{n}],..,G_{m}[X_{1},..,X_{n}]]\subseteq Y \
\mbox{for} \ X_{j}\in \phi_{j}, j\in [n]\} = $

\noindent $\{Y\subseteq A  :  H[X_{1},..,X_{n}] \subseteq Y \ \mbox{for } X_{j}\in \phi_{j}, j\in [n]\} = 
{\fl}(H)(\phi_{1},\ldots ,\phi_{n})$.
\end{proof}

\begin{proposition} 
\label{1.5}
For any $n$-ary function $F$ in A and filters
$\phi_{1},\ldots,\phi_{n}$ on A the following holds: 
$$
{\fl}(R_{F})(\phi_{1},\ldots,\phi_{n},{\fl}(F)(\phi_{1},\ldots,\phi_{n})).
$$
\end{proposition}

\medskip
\begin{proof}

First, note that $F[X_{1},\ldots ,X_{n}] \ = \
\langle R_{F} \rangle _{n+1}(X_{1},\ldots ,X_{n})$, and
hence
\[(R_{F})_{n+1}(\phi_{1},\ldots ,\phi_{n},{\fl}(F)(\phi_{1},\ldots ,\phi_{n})).\]

    Now, let $i\in [n]$, $X'_{j}\in \phi_{j}, j\in [n+1]\setminus\{i\}$, and $X\in {\fl}(F)(\phi _{1},\ldots,\phi_{n})$.  
    \\ 
    Then $F[X''_{1},\ldots ,X''_{n}]\subseteq X$ for some $X''_{j}\in \phi_{j}, j\in [n]$.  
\\ 
Therefore, $X_{j}=X'_{j}\cap X''_{j} \in \phi_{j}$ and $F[X_{1},..,X_{i-1},X''_{i},X_{i+1},..,X_{n}]
\subseteq $ X.  
\\ 
Hence ($X_{1},..,X_{i-1}, X_{i+1},..,X_{n}$ are non-empty),
\\ 
$X''_{i}\subseteq \{x_{i}\in A  :  F(x_{1},..,x_{i},..,x_{n})=x$ for $x_{j}\in X_{j}, j\in [n+1]\setminus\{i\}, x\in X\} \subseteq$
\\ 
$\{x_{i}\in A  :  F(x_{1},..,x_{i},..,x_{n})=x$ for $x_{j}\in X'_{j}, j\in [n+1]\setminus\{i\}$, and $x\in X\} =$
\\ 
$\langle R_{F} \rangle (X'_{1},..,X'_{i-1},X'_{i+1},..,X'_{n},X)$.

Thus, the latter set belongs to $\phi_{i}$, hence
$(R_{F})_{i}(\phi_{1},... ,\phi_{n},{\fl}(F)(\phi _{1},...,\phi_{n}))$ holds.  
 Therefore, $ {\fl}(R_{F})(\phi_{1},\ldots,\phi_{n},{\fl}(F)(\phi _{1},\ldots ,\phi_{n}))$ holds, too.
\end{proof}

Thus, the filter extension of a function agrees with the filter
extension of its graph in the sense  given by Proposition \ref{1.5}. However, the filter extension of a graph of a function of more than one argument need not be a functional relation, so the stronger claim that one could naturally expect to hold, namely, that 
$ \fl(R_F)(\varphi_1,\ldots,\varphi_n,\phi)$ iff 
 $\psi={\fl}(F)(\varphi_1,\ldots,\varphi_n)$, fails. 
 A simple example is provided by the binary function 
 $F: A^2 \to A$, where $A =  \{0,1\}$, 
 defined as $F(a,b) = 0$ if $a=b$, else  $F(a,b) = 1$.  
Indeed, let
$
\varphi_1=\varphi_2=\fl_A[A]=\{A\} 
$
be the proper principal filter generated by \(A\) and 
$
\psi=\uf_A[0]=\bigl\{\{0\},A\bigr\} 
$ be 
the principal ultrafilter generated by \(0\).
Then 
\(
\fl(R_F)(\varphi_1,\varphi_2,\psi)
\)
holds, whereas
\(
\psi\ne \fl(F)(\varphi_1,\varphi_2).
\) That claim, however, does hold for unary functions.

\begin{proposition} \label{1.6}~

\begin{enumerate}
\item If $F$ is an $n$-ary function in A and $\phi_{1},\ldots,\phi_{n}$ are proper principal filters on $A, \ \phi_{i}={\fl}[X_{i}]$,
then
\[ {\fl}(F)(\phi_{1},\ldots ,\phi_{n}) = \{X\subseteq A  :  F[X_{1},\ldots ,X_{n}]\subseteq X\} = {\fl}_A(F[X_{1},\ldots ,X_{n}]).
\]

\item  If $\phi_{1},\ldots ,\phi_{n}$ are principal ultrafilters, 
$\phi_{i} = {\uf}_{A}[x_{i}]$, \\ 
then ${\fl}(F)(\phi _{1},\ldots ,\phi_{n})$ is a principal ultrafilter and
$$
{\fl}(F)(\phi_{1},\ldots ,\phi_{n}) = {\uf}_{A}[F(x_{1},\ldots,x_{n})].
$$
\end{enumerate}
\end{proposition}

\medskip
\begin{proof}
Straightforward from the definition.
\end{proof}

    The rest of this section is devoted to the problem of
defining an \defstyle{ultrafilter} extension ${\uf}(F)$ of a
function F.  As we see from the last proposition, ${\fl}(F)$
works well on the principal ultrafilters.  Besides, there is
another important case when it is easy to see that ${\fl}(F)$
preserves ultrafilters.

\begin{proposition} \label{1.7}
 If $F$ is unary 
 and $u\!\in\! {\U}(A)$ then ${\fl}(F)(u)\! \in\! {\U}(A)$.
\end{proposition}

\begin{proof}    Let $u\in {\U}(A)$ and suppose that $X \not\in {\fl}(F)(u)$.  
\\
Then
 $\{x\in A  :  ~F(x)\in X\} \not\in u$, 
 \\ 
 hence $\{x\in A  :  ~F(x)\in A \setminus X\} \in u$ , so $A \setminus X \in {\fl}(F)(u)$.
\end{proof}

    Thus, if A is finite (hence all ultrafilters are principal), or
if only unary functions are considered, then ${\fl}(F)$ restricted
to ${\U}(A)$ acts as expected from an ultrafilter extension.
In general, however, ${\fl}(F)$ restricted to ${\U}(A)$ does not work since ${\fl}(F)$ does not preserve free
ultrafilters.  Here is a simple example.
    Let $A = \N, \ X = 2\N, \ u_{1},u_{2}$ be
arbitrary free ultrafilters,  and

\[ F(m,n) = \left\{ \begin{array}{ll}
    0 & \mbox{if}\ \ m\leq n; \\
    1 & \mbox{if}\ \ m>n.
    \end{array}
    \right. \]

    Then $F[X_{1},X_{2}] = \{0,1\}$ for any $X_{1}\in u_{1}, X_{2}\in u_{2}$ since both $X_{1}$ and $X_{2}$ are infinite.  
Thus, neither $X$ nor $\N \setminus X$ belongs to 
${\fl}(F)(u_{1},u_{2})$.

    Still, we would like the notion of ultrafilter extension of a
function to agree both with its filter extension and with the
ultrafilter extension of its graph.  To this end it is
natural to require for every tuple of ultrafilters $(u_{1},\ldots ,u_{n})$ that
${\uf}(F)(u_{1},\ldots ,u_{n})$ is an ultrafilter extending the
filter ${\fl}(F)(u_{1},\ldots ,u_{n})$.  There seem to be two
reasonable ways to meet this requirement.  One of them is to introduce
the ultrafilter extension of $F$ as a {\em  multi-valued} function:
\[
{\uf}[F](u_{1},\ldots,u_{n}) = \{u\in {\U}(A)  :   {\fl}(F)(u_{1},\ldots,u_{n}) \subseteq  u\}.
\]

    This approach, although natural, would lead to expected complications in the algebraic theory of the ultrafilter
extensions.  Still, in areas where multi-valued mappings are of
common interest, e.g. in topology, this might be the right approach.
The other solution is to introduce a uniform selector function for
the set of all ultrafilters extending ${\fl}(F)(u_{1},\ldots,u_{n})$, 
which is to select the value of ${\uf}(F)(u_{1},\ldots,u_{n})$ in 
a ``canonical" way. I propose such a selector defined as
follows: for any $u_{1},\ldots ,u_{n} \in  {\U}(A)$,
\begin{equation}
{\uf}(F)(u_{1},\ldots,u_{n}) =
\label{(6)}
\end{equation}
\[
\{X\subseteq A  :  ~\{x_{1}  :  \ldots \{x_{n}  :  ~F(x_{1},\ldots,x_{n})\in X\}~\in ~u_{n}\}\ldots \}~\in ~u_{1}\}.
\]

\begin{proposition} \label{1.8}
If $F$ is an $n$-ary function in A and $u_{1},\ldots ,u_{n} \in {\U}(A)$, then
 ${\uf}(F)(u_{1},\ldots ,u_{n})$, defined as above, is
an ultrafilter on A which contains ${\fl}(F)(u_{1},\ldots ,u_{n})$.
\end{proposition}

\begin{proof} 
For technical simplicity I only consider here the case $n=2$.
Let us denote $ F_{X}(x) = \{y  :   F(x,y)\in X\}$ for any
$X\subseteq A$ and $x\in A$, and $ F_{X}(u) = (x  :   F_{X}(x)\in u\}$
for any $u\in {\U}(A)$.
We will prove that
$${\uf}(F)(u_{1},u_{2}) = \{X\subseteq A  :   F_{X}(u_{2}) \in u_{1}\} $$

is an ultrafilter.

\begin{enumerate}
\item $ \emptyset  \not\in  {\uf}(F)(u_{1},u_{2})$ since
$F_{\emptyset }(x) = \emptyset$ for every $x\in A$ and $\emptyset \not\in  u_{2}$.

\item Let $X,Y \subseteq  A$. For every $x\in A, \ F_{X\cap Y}(x) = F_{X}(x)~\cap ~F_{Y}(x)$,
hence $F_{X\cap Y}(u_{2}) = F_{X}(u_{2})~\cap ~F_{Y}(u_{2})$,
and therefore $F_{X\cap Y}(u_{2}) \in u_{1}$ iff
$F_{X}(u_{2}) \in u_{1}$ and $F_{Y}(u_{2}) \in u_{1}$,
i.e. $X\cap Y \in {\uf}(F)(u_{1},u_{2})$
iff $X,Y \in {\uf}(F)(u_{1},u_{2})$.

\item For every $X\subseteq A$ and $x\in A, \
F_{A \setminus X}(x) = A \setminus F_{X}(x)$,
hence $F_{A \setminus X}(u_{2}) = A \setminus F_{X}(u_{2})$, 
and therefore 
$F_{A \setminus X}(u_{2}) \in u_{1}$ iff not $F_{X}(u_{2}) \in u_{1}$, i.e. 
$A \setminus X \in {\uf}(F)(u_{1},u_{2})$ iff not $X \in {\uf}(F)(u_{1},u_{2})$.
\end{enumerate}

Thus ${\uf}(F)(u_{1},u_{2})$ is an ultrafilter.

\medskip
    Now, let $X \in {\fl}(F)(u_{1},u_{2})$.  This means that 
    there are $X_1 \in u_1$ and $X_2 \in u_2$ such that 
    $F(x_{1},x_{2}) \in X$ 
for every $x_{1}\in X_{1}$ and $x_{2}\in X_{2}$.  Therefore, for every 
$x_{1}\in X_{1}, \ X_{2} \subseteq F_{X}(x_{1})$, hence $F_{X}(x_{1}) \in u_{2}$.  
Thus $X_{1} \subseteq F_{X}(u_{2})$, hence $F_{X}(u_{2}) \in u_{1}$, so 
$X \in {\uf}(F)(u_{1},u_{2})$.  Therefore 
${\fl}(F) (u_{1},u_{2}) \subseteq {\uf}(F)(u_{1},u_{2})$.

\medskip
This proof routinely generalizes for an arbitrary $n$, though with a substantial technical overhead.
\end{proof}

Thus,  we have a uniform and natural (at least,
as shown further, having natural algebraic properties)
way of restricting ${\uf}[F]$ to a function ${\uf}(F)$.

\begin{definition}
    ${\uf}(F)$, defined by (\ref{(6)}), is  an 
    \defstyle{ultrafilter extension of the function $F$ in ${\U}(A)$}.
\end{definition}

%\medskip
Still, I must note that the above definition is not
completely satisfactory since the result of the construction in (\ref{(6)})  
crucially depends on the order in which we
trace the arguments  of the function F. For instance, if $F$ is a
binary function, we can also introduce
    $$ {\uf}'(F)(u_{1},u_{2}) = \{X\subseteq
 A  :  ~\{x_{2}  :  ~\{x_{1}  :  ~F(x_{1},x_{2})\in X\}~\in ~u_{1}\}~\in ~u_{2}\} $$
and similarly prove that ${\uf}'(F)(u_{1},u_{2}) \in {\uf}[F](u_{1},u_{2})$.  
Thus,  we have (at least) two natural rivals for the title ``ultrafilter
extension" of the function F.  It is easy to show that they may be
different.  For instance, in the example following Proposition \ref{1.7} one can easily see that
$2\N \in {\uf}(F)(u_{1},u_{2})$, while $2\N \not\in {\uf}'(F)(u_{1},u_{2})$.  

A bit more complicated
example shows that, even if the binary function $F$ is commutative,
the two canonical extensions of $F$ can be different.

\begin{example} 
\label{example:ue}
Let $A=\N, F(m,n) = m+n$ and
 $$ X = \bigcup \{[2^{n},2^{n+1}]  :   n \in 2\N\} = \{1,2,4,5,6,7,8,16,\ldots \}.  
$$
For any $Y\subseteq \N\hbox{ and }n\in \N$, denote $Y-n = \{m\in \N  :   m+n\in Y\}$.

Now, consider the family $\Phi_{1} = \{X-n  :  n\in \N\}$.  For every $n\in \N$, the set $X\cap (X-1)\cap \ldots \cap (X-n)$ is infinite.  
Intuitively, this is because the intervals making up $X$ have unboundedly increasing lengths of 
$2^m$ for all even $m$,  
eventually exceeding any fixed shift amount $n$, so the intersections of their shifts in all shifted copies of $X$ are also intervals of unboundedly increasing lengths. 
Therefore, $\Phi_{1}$ is contained in some
free ultrafilter $u_{1}$ on $\N$.  Likewise, the family $\Phi_{2} = \{(\N \setminus X)-n  :   n\in \N\}$ is contained in
some free ultrafilter $u_{2}$ on $\N$.  Now, \\ 
    $ {\uf}(F)(u_{1},u_{2}) = \{Z\subseteq \N  :   \{n  :  \{m  :   n+m\in Z\} \in u_{2}\} \in u_{1}\} = \\ 
    \{Z\subseteq \N  :   \{n  :   Z-n \in u_{2}\} \in u_{1}\}$ \\ 
contains $\N \setminus X$ and not $X$, while ${\uf}'(F)(u_{1},u_{2})$ contains $X$ (and not $\N \setminus $X).

    Since $F$ is commutative, ${\uf}'(F)(u_{1},u_{2}) = {\uf}(F)(u_{2},u_{1})$ and, thus, 
    we also see that 
    ${\uf}(F)$ is not commutative, i.e.  the ultrafilter extension as
introduced by (\ref{(6)})  does not preserve even such a simple identity as
commutativity.  
\end{example} 

Another potential flaw of that ultrafilter extension
is that it does not enjoy the property of filter extensions stated in
Proposition \ref{1.4}. 
That can be easily exemplified by the functions

\[ f(x,y) = \left\{ \begin{array}{ll}
    0 & \mbox{if}\ x=y; \\
    1 & \mbox{otherwise} \\
    \end{array}
    \right. \]
and $g(x) = f(x,x) = 0.$

\medskip 
In general, for an $n$-ary function $F$ there might be
as many as $n!$ different candidates for an ultrafilter extension of
$F$, constructed in the way described above.  
I will call all these candidates 
\defstyle{canonical extensions of} F.

    On the other hand, all canonical extensions of
a function, being symmetrically defined, enjoy the same general
properties, i.e.  each of them would serve our purposes equally well.
Thus, the choice of the ``right" extension amongst the canonical ones
is essentially a matter of some technical convention.  So, I will 
conclude this discussion by raising the question:

\textsl{Is there a natural and uniform way to introduce a (unique)
ultrafilter extension of a function that is ``better" than the construction 
given by 
(\ref{(6)})?}
The Second Main Theorem in \cite{Saveliev2011} suggests a negative answer to this question, as noted in Section \ref{subsec:related}.

\section{Filter and ultrafilter extensions of structures}
\label{sec:extstr}

\subsection{Filter and ultrafilter extensions of structures: definitions}
\label{subsec:extstr}

\begin{definition}
Let $\A  = \langle A;F_{1},\ldots,F_{n},\ldots;R_{1},\ldots,R_{m},\ldots \rangle $ be a
structure of an arbitrary signature $\sigma $.
\begin{enumerate}
\item The \defstyle{filter extension} of $\A$ is the structure
$$
{\Fi}(\A) = \langle {\Fi}(A);{\fl}(F_{1}),\ldots,{\fl}(F_{n}),\ldots;{\fl}(R_{1}),\ldots,{\fl}(R_{m}),\ldots \rangle .
$$
\item
    The \defstyle{principal~filter extension} of $\A$ is the
substructure (by  propositions  \ref{1.1} and \ref{1.6}) ${\Fi}_{\p} (\A)$ of ${\Fi}(\A)$, consisting of the
principal filters on $\A$.

\item The \defstyle{ultrafilter extension} of $\A$ is the structure
$$
{\U}(\A) = \langle {\U}(A);{\uf}(F_{1}),\ldots,{\uf}(F_{n}),\ldots;{\uf}(R_{1}),\ldots,{\uf}(R_{m}),\ldots \rangle .
$$

\item  The \defstyle{power structure of} $\A$ (cf. \cite{GratzerWhitney84} and
\cite{Bri93}) is the structure
    $$ {\pset}^{+}(\A) = \langle {\pset}^{+}(A);\p(F_{1}),\ldots ,{\p}(F_{n}),\ldots ;{\p}(R_{1}),\ldots ,{\p}(R_{m}),\ldots  \rangle, $$
where
$$
{\p}(F)(X_{1},\ldots,X_{n}) = F[X_{1},\ldots,X_{n}]
$$
and
    $$ {\p}(R)(X_{1},... ,X_{n+1}) \hbox{ iff }X_{i}\!\subseteq\! \langle R \rangle _{i}(X_{1},..,X_{i-1},X_{i+1},..,X_{n+1})\hbox{ for all }i\in [n+1].  $$
\item  
Respectively, $ {\pset}(\A)$ denotes the \defstyle{full power structure of} $\A$, with domain 
$ {\pset}(A)$.
 
\end{enumerate}
\end{definition}

    Thus, ${\Fi}(\A), {\Fi}_{\p}(\A), {\pset}^{+}(\A )$, and ${\U}(\A)$ have the same signature as
$\A$.  Yet,  although ${\U}(A) \subseteq \Fi(A), {\U}(\A)$ is not a substructure of ${\Fi}(\A)$
since the interpretations of functional symbols in these structures do
not agree.

    The following two propositions follow from prop.  \ref{1.1} and
\ref{1.6}.

\begin{proposition} \label{2.1}
    The mapping $\alpha : {\pset}^{+}(\A) \rightarrow {\Fp}(\A)$ 
    where 
$\alpha (X) = {\fl}_{\A }[X]$ 
is an isomorphism.
\end{proposition}

    Thus, the power structure of a structure is isomorphically
embedded into the filter extension of the structure.  When the \emph{full} 
power structure ${\pset}(\A)$, based on the set of {\em  all}
subsets of the underlying structure, is considered, a similar result
holds; see the concluding comments for more details.

\begin{proposition} \label{2.2}~
\begin{enumerate}
\item The mapping $\epsilon _{\A }: \A  \rightarrow {\U}(\A)$
    where 
$
\epsilon _{\A }(x) = {\uf}_{A}[x]
$
is an isomorphic embedding.

    \item The same mapping is an isomorphic embedding of $\A$
into ${\Fp}(\A)$ and hence into ${\Fi}(\A)$.
\end{enumerate}
\end{proposition}

I will call $\epsilon _{\A }$ the \defstyle{canonical embedding}
of $\A$ into ${\U}(\A)$, respectively into ${\Fi}_{\p}(\A)$ and ${\Fi}(\A)$.

\begin{corollary}
    If $\A$ is finite then $\A  \cong {\U}(\A)$.
\end{corollary}

\medskip
    Henceforth a signature $\sigma $ is fixed and, unless
otherwise specified, all considered structures will be of signature $\sigma
$.  We will assume that $\sigma $ contains an equality symbol = which
will always have the standard interpretation.

\subsection{Some remarks on historical origins and related work}
\label{subsec:related}

Many years after the introduction of ultrafilter extension of functions defined above in \cite{Gor07},  
I became aware that the special case of that construction for semigroups given in Example \ref{example:ue} was essentially introduced already in the 1960s by R. Ellis, cf \cite{HindmanStrauss+2012} and  \cite{Saveliev2011}, 
as the standard extension of addition to $\beta \N$ and used in the literature on Stone-\v Cech-compactification of semigroups.   

The concept of ultrafilter extension of structures developed here originates from Stone's representation theorem 
for Boolean algebras, later extended to Boolean algebras with operators (in particular, modal algebras) by J\'onnson and Tarski in \cite{JoT51}. 
In the 1970s the construction of ultrafilter extension was applied to Kripke frames and general frames in the context of model theory of modal logic \cite{GorOtto06}, where it plays a very important role as one of the four main model-theoretic constructions, especially demonstrated by some fundamental preservation results in modal logic by Goldblatt and Thomason in \cite{GoldblattThomason74}. 
The  term ``ultrafilter extension" itself was apparently first introduced by van Benthem in \cite{Ben79Canonical}. These papers also gave the original motivation for the present work.   

More recently, in \cite{Saveliev2011}, Saveliev introduced independently from  \cite{Gor07} ultrafilter extensions of structures (in his terminology, `models'), where the ultrafilter extension of functions is essentially the same as the one proposed here and the ultrafilter extension of relations uses the same idea as the one for functions, thus it differs from the ultrafilter extension of relations defined here. 
Roughly, his construction is in the spirit of the one used in Stone-\v Cech-compactification of semigroups mentioned above, whereas the one proposed here follows the  approach by J\'onsson and Tarski  in \cite{JoT51}. 
Still, both his and my constructions share the same main properties, as detailed in the First and Second Extension Theorems in  \cite{Saveliev2011}. The latter theorem shows that the ultrafilter extension of a structure behaves essentially exactly like the largest (Stone-\v Cech) compactification. That theorem has a close analogue for the extensions defined here, as shown  in Theorem 1.13 in \cite{PoliakovSaveliev2021}, of which Theorem \ref{3.2} here is essentially a special case. It also suggests that there is no ``better" alternative definition of ultrafilter extension of functions than the one defined here in Section \ref{subsec:Filter and ultrafilter extensions of functions} and in \cite{Saveliev2011}.  

Saveliev's construction of ultrafilter extension of structures in \cite{Saveliev2011}, further studied \emph{inter alia} in \cite{SavelievShelah2019,Saveliev2020,PoliakovSaveliev2021}, appears to be more topologically motivated, though the main results are not so much results in general topology, but rather concerning the  model-theoretic properties of that construction, which turn out to be naturally described using the language of topology. In particular, 
that construction was proved in \cite{SavelievShelah2019} not to preserve elementary equivalence, whereas \cite{Saveliev2020} contains a complete description of how each of the two ultrafilter extensions of binary relations mentioned above interacts with Boolean operations and obtains various characterisations of both.  A main point in \cite{PoliakovSaveliev2021} is the idea of interpreting function and relation symbols not as operations and relations, but as ultrafilters over them. The reader is also referred to the introduction of  \cite{PoliakovSaveliev2021} for further details on the links of the construction studied there to related topological and model-theoretic constructions partly mentioned above, as well as to \cite{Saveliev2012Ultrafilter,Saveliev2015Ultrafilter,Polyakov2025Combinatorial,PoliakovSaveliev2025Generalizations} for related works on the topic by Saveliev and Poliakov.

%%%%%%%%%%%%%%%%%%%%%%%%%%%%%%%%%
\section{Filter and ultrafilter extensions of homomorphisms and substructures}
\label{sec:homsub}

\begin{proposition} \label{3.1}
Let $\A ,\B$ be structures and $\gamma :~\A ~\rightarrow ~\B$ be a mapping.   
Then: 

\begin{enumerate}

\item For every $\phi \in {\Fi}(\A)$ the set
$$ \gamma [\phi ] = \{Y\subseteq \dom(\B) \  :  \ \gamma [X] \subseteq Y \mbox{ for some } X\in \phi \} $$
is a filter on $\B$.

    \item If $\phi $ is a principal filter on $\A , \phi = {\fl}[X]$, then $\gamma [\phi ]$ is a principal filter on $\B$ and
$\gamma [\phi ] = {\fl}[\gamma [X]]$.

    \item For every $\phi \in {\U}(\A), \ \gamma [\phi ]$ is
an ultrafilter on $\B$.

    \item If $\phi $ is a principal ultrafilter on $\A , \phi = {\uf}[x]$, then $\gamma [\phi ]$ 
    is a principal ultrafilter on
$\B$, at that, $\gamma [\phi ] = {\uf}[\gamma (x)]$.
\end{enumerate}
\end{proposition}

\begin{proof}
~
\begin{enumerate}
\item The proof basically repeats that of Proposition \ref{1.3} for the case
of unary function.

\item This is straightforward.

\item  Adding to (1)  the argument from the proof of Proposition \ref{1.7}.

\item  This follows directly from (2).

\end{enumerate}
\end{proof}

\begin{definition}
Let $\gamma :~\A ~\rightarrow ~\B$.

\begin{enumerate}
    \item The mapping \ ${\fl}(\gamma ):~{\Fi}(\A)\rightarrow {\Fi}(\B)$, 
    defined by $ {\fl}(\gamma )(\phi ) = \gamma [\phi ]$
is the \defstyle{filter extension of the mapping} $\gamma $.

    \item The restriction ${\fp}(\gamma ):~{\Fp}(\A)\rightarrow ~{\Fp}(\B)$ of 
    ${\fl}(\gamma )$ is the \defstyle{principal~filter
extension} of $\gamma $.

    \item The restriction ${\uf}(\gamma ):~{\U}(\A)\rightarrow ~{\U}(\B)$ of 
    ${\fl}(\gamma )$ is 
the \defstyle{ultrafilter extension of} $\gamma $.

\end{enumerate}
\end{definition}

\begin{theorem} \label{3.2}  
Let $\gamma :~\A ~\rightarrow ~\B$.  Then

\begin{enumerate}

\item The diagram on Figure \ref{fig2} is commutative.
\begin{figure}[htb]
\begin{center}
\setlength{\unitlength}{9mm}

\begin{picture}(7,4)
\put(1,3){$\A$}

\put(1.5,3){\vector(1,0){4.4}}
\put(3.5,3.3){${\gamma}$}

\put(1.2,2.8){\vector(0,-1){2.5}}
\put(0.7,1.5){${\epsilon_\A }$}

\put(6,3){$\B$}
\put(6.2,2.8){\vector(0,-1){2.5}}
\put(6.4,1.5){${\epsilon_\B}$}

\put(1,0){${\U}(\A)$}
\put(2,0){\vector(1,0){4}}
\put(3.3,0.3){${{\uf}(\gamma)}$}

\put(6,0){${\U}(\B)$}

\end{picture}
\end{center}
\caption{Commuting mappings and ultrafilter extensions.}
\label{fig2} 
\end{figure}
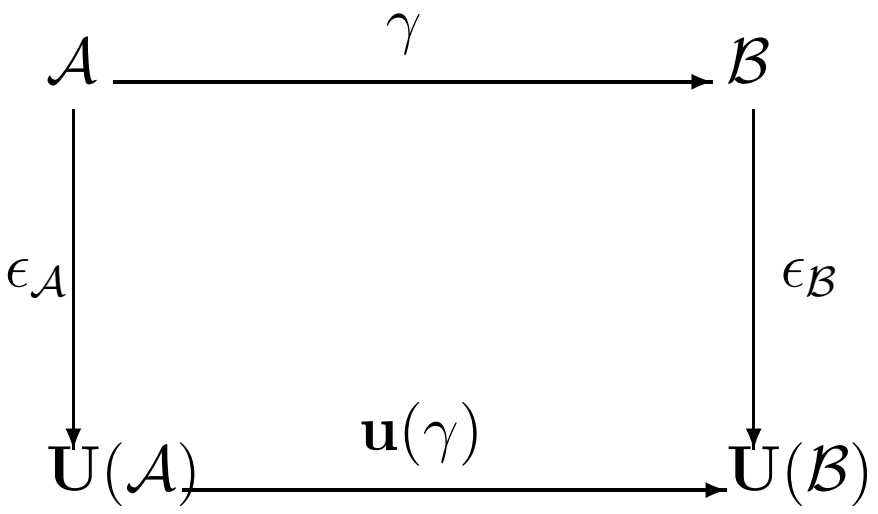

\item If $\gamma $ is injective then
${\fl}(\gamma ), {\fp}(\gamma )$, and ${\uf}(\gamma )$
are injective.

\item     If $\gamma $ is surjective, then
${\fl}(\gamma ), {\fp}(\gamma )$, and ${\uf}(\gamma )$
are surjective.

    \item If $\gamma $ is a homomorphism then
${\fl}(\gamma ), {\fp}(\gamma )$, and ${\uf}(\gamma )$
are homomorphisms.

    \item If $\gamma $ is an isomorphic embedding (resp. isomorphism) then
${\fl}(\gamma ), {\fp}(\gamma )$, and ${\uf}(\gamma )$
are isomorphic embeddings (resp. isomorphisms).
\end{enumerate}
\end{theorem}

%\medskip
\begin{proof}
Let $A= \dom(\A)$ and $B= \dom(\B) $.

\begin{enumerate}
\itemsep = 1pt

\item Follows from Proposition \ref{3.1}(4). 

\item Let $\gamma $ be injective and ${\fl}(\gamma )(\phi_{1}) =
{\fl}(\gamma )(\phi_{2}) = \psi $ for some $\phi_{1},\phi_{2}\in {\Fi}(A)$.  
Then $\gamma [X_{1}]\in \psi $ for every $X_{1}\in \phi_{1}$, hence 
$\gamma [X_{2}]\subseteq \gamma [X_{1}]$ for some
$X_{2}\in \phi_{2}$, and therefore $X_{2}\subseteq X_{1}$ (since 
$\gamma $ is injective), so $X_{1}\in \phi_{2}$.  Thus $\phi_{1}\subseteq \phi_{2}$.  
Likewise, $\phi_{2}\subseteq \phi_{1}$,
hence $\phi_{1}=\phi_{2}$.
\\ 
    Now, it immediately follows that ${\fp}(\gamma )$
and ${\uf}(\gamma )$ are injective, too.

\item Let $\gamma $ be
surjective and $\psi \in {\Fi}(B)$.  Consider the set
    $$ \phi = \{X\subseteq A \  :  \ \gamma ^{-1}[Y] \subseteq X\hbox{ for some }Y\in \psi \}.  $$

We will show that $\phi $ is a filter on A:

\begin{enumerate}
\item  $\emptyset \not\in \phi $ since $\gamma ^{-1}[Y] = \emptyset $ iff $Y = \emptyset $, for $\gamma $ is surjective.

\item $A = \gamma ^{-1}[B]$, hence $A\in \phi $.

\item Obviously $\phi $ is closed under supersets.

\item  If $X_{1},X_{2}\in \phi $ then $\gamma^{-1}[Y_{1}] \subseteq X_{1}$ and $\gamma ^{-1}[Y_{2}] \subseteq X_{2}$ for
some $Y_{1},Y_{2}\in \psi $.  Then $Y_{1}\cap Y_{2}\in \psi $ and
$\gamma ^{-1}[Y_{1}\cap Y_{2}] \subseteq \gamma ^{-1}[Y_{1}] \cap \gamma ^{-1}[Y_{2}] \subseteq X_{1}\cap X_{2}$, hence 
$X_{1}\cap X_{2}\in \phi $.
\end{enumerate}

    Now it remains to show that ${\fl}(\gamma )(\phi ) = \psi $.
Indeed, for every $Y\in \psi, \ \gamma ^{-1}[Y]\in \phi $ and $\gamma[\gamma ^{-1}[Y]] = Y$ (since $\gamma $ is surjective), 
hence $Y\in {\fl}(\gamma )(\phi )$, so $\psi \subseteq {\fl}(\gamma )(\phi )$.
Conversely, if $Z\in {\fl}(\gamma )(\phi )$, then $\gamma [X]\subseteq Z$ for some $X\in \phi $, 
and $\gamma ^{-1}[Y] \subseteq X$ for some $Y\in \psi $, hence 
$Y = \gamma [\gamma ^{-1}[Y]] \subseteq \gamma [X] \subseteq Z$, so $Z\in \psi $.  
Thus ${\fl}(\gamma )(\phi ) \subseteq \psi $ and, finally, ${\fl}(\gamma )(\phi ) = \psi $.

Therefore ${\fl}(\gamma )$ is surjective.

    If $\psi $ is a proper principal filter, $\psi = {\fl}[Y]$, then the
filter $\phi $, constructed above is ${\fl}[\gamma ^{-1}[Y]]$.
Thus, ${\fp}(\gamma )$ is surjective.

As for ${\uf}(\gamma )$, given an ultrafilter $\psi $ from ${\U}(\B)$, the filter $\phi $ constructed above is contained in
some ultrafilter $u\in {\U}(\A)$.  Then $\psi = {\fl}(\gamma )(\phi ) \subseteq {\fl}(\gamma )(u) = {\uf}(\gamma)(u)$.  
Therefore $\psi = {\uf}(\gamma )(u)$ since both sides are ultrafilters.  Thus, ${\uf}(\gamma )$ is surjective.

\item  Let $\gamma $ be a homomorphism.

    4.1) Let $F$ be an $n$-ary functional symbol from the signature
$\sigma $ and $\phi_{1},\ldots ,\phi_{n}$ be filters on A.  Then we
must show that
$${\fl}(\gamma )({\fl}(F^{\A })(\phi
_{1},\ldots ,\phi_{n})) = {\fl}(F^{\B})({\fl}(\gamma )(\phi
_{1}),\ldots ,{\fl}(\gamma )(\phi _{n})).$$

    The key observation here is that for any subsets
$X_{1},\ldots ,X_{n}$ of A,
$$
\gamma [F^{\A }[X_{1},\ldots
,X_{n}]] = F^{\B}[\gamma [X_{1}],\ldots
,\gamma [X_{n}]],
$$
    which immediately follows from the fact that $\gamma $
is a homomorphism.

Now,
${\fl}(\gamma )({\fl}(F^{A})(\phi_{1},\ldots,\phi_{n})) = $
\\
$\{Y\subseteq B:  \gamma [X] \subseteq Y\hbox{\, for some }X \in {\fl}(F^{\A })(\phi_{1},\ldots ,\phi_{n})\} = $
\\
$\{Y\subseteq B: \gamma [F^{\A }[X_{1},\ldots,X_{n}]] \subseteq  Y\hbox{ for some }X_{1}\in \phi_{1},\ldots,X_{n}\in \phi_{n}\} =
$
\\
$\{Y\subseteq B  :  F^{\B}[\gamma [X_{1}],\ldots ,\gamma [X_{n}]] \subseteq Y\hbox{ for some }X_{1}\in \phi_{1},\ldots,X_{n}\in \phi_{n}\} = $
\\
$\{Y\subseteq B :  F^{\B}[Y_{1},\ldots ,Y_{n}] \subseteq Y$ for some $Y_{1}\in {\fl}(\gamma )(\phi _{1}),\ldots,Y_{n}\in {\fl}(\gamma )(\phi _{n})\} = $
\\ 
${\fl}(F^{\B})({\fl}(\gamma )(\phi _{1}),\ldots ,{\fl}(\gamma )(\phi_{n}))$.

\medskip
4.2) Let $R$ be an $n+1$-ary relational
symbol from $\sigma $ and $\phi_{1},\ldots , \phi_{n+1}$ be filters
on A.  Then we must show that ${\fl}(R^{\A })(\phi_{1},\ldots,\phi_{n+1})$ implies 
${\fl}(R^{\B})({\fl}(\gamma )(\phi_{1}),\ldots ,{\fl}(\gamma )(\phi _{n+1}))$.

    Let ${\fl}(R^{\A })(\phi_{1},\ldots ,\phi_{n+1})$
and $Y_{i}\in {\fl}(\gamma )(\phi _{i})$  for every $i\in [n]$.  
Then for every $i\in [n]$ there is  $X_{i}\in \phi_{i}$, such that  
$ \gamma [X_{i}] \subseteq Y_{i}$, 
and $\langle R^{\A } \rangle _{n+1}(X_{1},\ldots ,X_{n}) \in \phi_{n+1}$.  
For every $x\in ~\langle R^{\A } \rangle _{n+1}(X_{1},\ldots ,X_{n})$
and $y_{1}=\gamma (x_{1})~\in ~Y_{1},\ldots , y_{n}=\gamma (x_{n})~\in~Y_{n}, R^{\B}(y_{1},\ldots ,\ y_{n}\gamma (x))$ holds.
Therefore
$ \gamma [\langle R^{\A } \rangle _{n+1}(X_{1},\ldots ,X_{n})] \subseteq \langle R^{\B} \rangle _{n+1}(Y_{1},\ldots ,Y_{n})$.
Hence
$\langle R^{\B} \rangle _{n+1}(Y_{1},\ldots ,Y_{n}) \in  {\fl}(\gamma )(\phi_{n+1})$.
\\ 
Thus,
${\fl}(R^{\B})({\fl}(\gamma )(\phi _{1}),\ldots ,{\fl}(\gamma )(\phi _{n+1}))$ holds.

    Now, since ${\fp}(\gamma )$ is a restriction of
the homomorphism ${\fl}(\gamma )$ to the
substructure ${\Fp}(\A)$, it is a homomorphism,
too.

    As for ${\uf}(\gamma )$, we only have to take care of the
functional symbols, since the interpretations of the relational ones
in filter and ultrafilter extensions agree. Let
$F$ be an $n$-ary functional symbol from $\sigma $ and $u_{1},\ldots,u_{n}$ be ultrafilters on A.  
Then we must show that
$$
{\fl}(\gamma )({\fl}(F^{\A })(u_{1},\ldots,u_{n})) = {\fl}(F^{\B})({\fl}(\gamma )(u_{1}),\ldots,{\fl}(\gamma )(u_{n})).
$$

    Since both sides are ultrafilters, it is enough to prove
the inclusion $\subseteq $. \\ 
For technical simplicity we
  consider the case $n=2.$ Let
$Y \in {\fl}(\gamma )({\fl}(F^{\A })(u_{1},u_{2}))$,
i.e.  $\gamma [X]\subseteq Y$ for some $X\in {\fl}(F^{\A })(u_{1},u_{2})$. 
\\ 
Then
$W\!=\!\{x_{1}\in A  :  \{x_{2}\in A   :   F^{\A }(x_{1},x_{2}) \in X\} \in u_{2}\} \in u_{1}$.
\\ 
Let us fix $x_{1}\in W$.  Then,
$W(x_{1})=\{x_{2}\in A \  :  F^{\A }(x_{1},x_{2}) \in X\} \in u_{2}$.
\\ 
Hence, $\gamma [W(x_{1})] \in {\fl}(\gamma )(u_{2})$ and

    $\gamma [W(x_{1})] \subseteq  \{\gamma (x_{2}) \  :  x_{2}\in A  \mbox{ and } 
\gamma (F^{\A }(x_{1},x_{2}))\in \gamma [X]\} = $

$\{\gamma (x_{2}):
x_{2}\in A \ \mbox{and} \ F^{\B}(\gamma (x_{1}),\gamma (x_{2}))\in \gamma [X]\} \subseteq $
 
$\{y_{2}\in B \  :  F^{\B}(\gamma (x_{1}),y_{2})\in Y\}$.
\\
Therefore, the latter set belongs to ${\fl}(\gamma )(u_{2})$.
\\ 
Next, 
$\gamma [W] \subseteq \{y_{1}\in B \  :   \{y_{2}\in B \  : 
F^{\B}(y_{1},y_{2})\in Y\} \in {\fl}(\gamma )(u_{2})\}$ and
$\gamma [W] \in {\fl}(\gamma )(u_{1})$, 
hence $Y \in {\fl}(F^{\B})({\fl}(\gamma )(u_{1}),{\fl}(\gamma )(u_{2}))$, by
definition.

\item  If $\gamma $ is an isomorphic embedding then ${\fl}(\gamma)$ 
is injective and a homomorphism due to (2) and (4).  In addition,  
we have to show that ${\fl}(\gamma )$ is a strong homomorphism.  So,
let $R$ be an $n+1$-ary relational symbol and $\phi_{1},\ldots ,\phi_{n+1}$ be filters on $A$.  
Then we must show that
$$ {\fl}(R^\B)({\fl}(\gamma )(\phi _{1}),\ldots ,{\fl}(\gamma )(\phi_{n+1}))\hbox{ implies }
    {\fl}(R^{\A })(\phi_{1},\ldots ,\phi_{n+1}).  $$

    Suppose ${\fl}(R^{\B})({\fl}(\gamma )(\phi _{1}),\ldots, {\fl}(\gamma )(\phi _{n+1}))$.  
We will prove that \\ 
$R^{\A }_{i}(\phi_{1},\ldots ,\phi _{n+1})$ holds for each $i\in [n+1]$.
For technical convenience, I consider the case when $i=n+1$; the
others are analogous.  So, let $X_{i}\in \phi_{i}, \ i\in [n]$.  Then
$\gamma [X_{i}]\in {\fl}(\gamma )(\phi _{i})$, hence 
$\langle R^{\B} \rangle _{n+1}(\gamma [X_{1}],\ldots ,\gamma [X_{n}]) \in {\fl}(\gamma)(\phi_{n+1})$. 
\\ 
 Therefore 
 $\gamma [X] \subseteq \langle R^{\B} \rangle _{n+1}(\gamma [X_{1}],\ldots ,\gamma [X_{n}])$ for some $X\in \phi_{n+1}$.  
 Now, the crucial fact to be used is that
    $$ \gamma [X] \subseteq \langle R^{\B} \rangle _{n+1}(\gamma [X_{1}],\ldots,\gamma [X_{n}])\hbox{ iff }X \subseteq \langle R^{\A } \rangle _{n+1}(X_{1},\ldots ,X_{n})  $$
    since $\gamma $ is an injective strong homomorphism.
It implies that \\ 
$\langle R^{\A } \rangle _{n+1}(X_{1},\ldots ,X_{n}) \in \phi_{n+1}$,
hence $R^{\A }_{n+1}(\phi_{1},\ldots ,\phi_{n+1})$ holds. 
\\
Thus, ${\fl}(R^{\A })(\phi_{1},\ldots ,\phi_{n+1})$.
    It follows immediately that ${\fp}(\gamma )$
and ${\uf}(\gamma )$ are isomorphic embeddings, too.

    Finally, if $\gamma $ is an isomorphism, i.e., a surjective
isomorphic embedding, then so are ${\fl}(\gamma), {\fp}(\gamma )$ and 
${\uf}(\gamma )$.
\end{enumerate}
\end{proof}

\begin{theorem} \label{3.3}
    If $\gamma :~\A ~\rightarrow ~\B$ is a
strong homomorphism then ${\fl}(\gamma ), {\fp}(\gamma )$ and ${\uf}(\gamma )$ are strong homomorphisms.
\end{theorem}

%\medskip
\begin{proof}
    We begin with ${\fl}(\gamma )$.  It is enough to consider the
case when $\gamma $ is surjective.  In the general case we can
decompose $\gamma $ into a strong homomorphism $\gamma _{1}:~\A ~\rightarrow ~\gamma [\A ]$, 
which is surjective, followed by
the identity embedding $\gamma _{2}:~\gamma [\A ]~\rightarrow ~\B$, 
which is a strong homomorphism, too.  
Then, by the case of surjective $\gamma $ and
Theorem \ref{3.2}(5), ${\fl}(\gamma )$ will be represented as a
composition of two strong homomorphisms, 
which itself is a strong homomorphism.

    So, let $\gamma $ be surjective.  Then ${\fl}(\gamma )$ is a
homomorphism and we only have to show in addition that it is strong.
Let $R$ be an $n+1$-ary relational symbol and $\phi_{1},\ldots ,\phi
_{n+1}$ be filters on A.  Then we must show that if
\[
    {\fl}(R^{\B})({\fl}(\gamma )(\phi_{1}),\ldots ,{\fl}(\gamma )(\phi _{n+1}))
\]
then there exist filters
$\omega _{1},\ldots ,\omega _{n+1}$ on A, such that
\begin{equation}
\label{(7)}
    {\fl}(\gamma )(\omega _{i}) = {\fl}(\gamma )(\phi_{i}), \ i\in [n+1],
\end{equation}
and
\begin{equation}
\label{(8)}
{\fl}(R^{\A })(\omega _{1},\ldots,\omega _{n+1}).
\end{equation}

We start with considering the following sets:
    $$
    \theta _{i} = \{X\subseteq A \  :  \gamma ^{-1}[\gamma[X']]\subseteq X\hbox{ for some }X'\in \phi_{i}\}, \mbox{ for } i\in [n+1].
$$

For every $i\in [n+1], \ \theta _{i}$ is a filter on A:

\begin{enumerate}

\item    If $\gamma ^{-1}[\gamma [X']] = \emptyset$ then
$X' = \emptyset ,\hbox{ hence }\emptyset \not\in \theta _{i}$.

\item  $\gamma ^{-1}[\gamma [A]]\subseteq A$, hence
$A\in \theta _{i}$.

\item $\theta _{i}$ is obviously closed under supersets.

\item  Let $X_{1},X_{2}\in \theta _{i}$, hence $\gamma^{-1}[\gamma [X'_{1}]]\subseteq X_{1}$ 
and $\gamma ^{-1}[\gamma[X'_{2}]]\subseteq X_{2}$ for some $X'_{1},X'_{2} \in \phi_{i}$.
Then $X'_{1}\cap X'_{2}=X' \in \phi_{i}$ and $\gamma ^{-1}[\gamma [X']] \subseteq \gamma ^{-1}[\gamma [X'_{1}]]\cap \gamma^{-1}[\gamma [X'_{2}]] \subseteq X_{1}\cap X_{2}$, hence
$X_{1}\cap X_{2}\in \theta _{i}$.
\end{enumerate}

Now, some observations:

\begin{itemize}
\item[a)] For every $X\subseteq A, X \subseteq  \gamma^{-1}[\gamma [X]]$.

\item[b)]  Let $X=\gamma ^{-1}[\gamma [X']]$ for some $X'\subseteq A$. 
\\ 
Then $\gamma ^{-1}[\gamma [X]] = \gamma ^{-1}[\gamma [\gamma^{-1}[\gamma [X']]]] = \gamma ^{-1}[\gamma [X']] = X$.  
Thus $X = \gamma ^{-1}[\gamma [X]]$.  I will call a set $X$ for which $X = \gamma ^{-1}[\gamma [X]]$ \defstyle{  regular}.

\item[c)] Thus, every $Y\in \theta _{i}$ contains a regular
set from $\theta _{i}\cap \phi_{i}$.

\item[d)] For every regular set $X\subseteq A$ and $x\in A, \gamma (x)\in \gamma [X]$ iff $x\in X$.

\item[e)] If $X_{1},X_{2}$ are regular then $X_{1}\cap X_{2}$ is regular:
    $$ X_{1}\cap X_{2} \subseteq \gamma ^{-1}[\gamma [X_{1}\cap X_{2}]] \subseteq \gamma ^{-1}[\gamma [X_{1}]]\cap \gamma ^{-1}[\gamma [X_{2}]] = X_{1}\cap X_{2}.  $$

\item[f)]  If all $X_{i}\in \phi_{i}, \ i\in [n]$, are regular then
$$
\langle R^{\B} \rangle _{n+1}(\gamma [X_{1}],\ldots,\gamma [X_{n}]) = \gamma [\langle R^{\A } \rangle _{n+1}(X_{1},\ldots,X_{n})].
$$

Indeed, 
$\langle R^{\B} \rangle _{n+1}(\gamma [X_{1}],\ldots ,\gamma [X_{n}]) =  \\ 
~\hspace{-6mm}\{\gamma (x) \!  :  \! x\in A  \mbox{ \small and } R^{\B}(\gamma (x_{1}),...,\gamma (x_{n}),\gamma (x))$ {\small for} 
$x_{1}\in X_{1},...,x_{n}\in X_{n}\}$ \\ 
(here we used that $\gamma$ is surjective) \\ 
= $\{\gamma (x) \  :  x\in A  \mbox{ and } 
R^{\A }x_{1},\ldots ,x_{n},x$ {\small for} $x_{1}\in X_{1},\ldots,x_{n}\in X_{n}\}$ \\ 
(using the fact that $\gamma $ is strong
and the property $d$ of regular sets) \\ 
$ = \gamma [\langle R^{\A } \rangle _{n+1}(X_{1},\ldots ,X_{n})]$.
\end{itemize}

Now, we consider the sets $\psi _{i} =$
\[ 
\{X\!\subseteq\! A :  \langle R^{\A } \rangle _{i}(X_{1},..,X_{i-1},X_{i+1},..,X_{n})\subseteq X\!\mbox{ for some
regular }\! X_{j}\in \theta _{j}, j\neq i\} \]

    We will show that $\psi _{i}$ is a filter on $A$, 
    for every $i\in [n+1]$.  
    For technical ease we only consider the case $i=n+1$; the others are analogous.

\begin{enumerate}
\item    $\emptyset \not\in \psi _{n+1}$.  Otherwise
$\langle R^{\A } \rangle _{n+1}(X_{1},\ldots ,X_{n}) = \emptyset $ for some
regular sets $X_{1}\in \theta _{1},\ldots X_{n}\in \theta _{n}$.  But
then
\\ 
$\emptyset = \gamma [\langle R^{\A } \rangle _{n+1}(X_{1},\ldots,X_{n})] = \\ 
\langle R^{\B} \rangle _{n+1}(\gamma [X_{1}],\ldots ,\gamma [X_{n}]) \in {\fl}(\gamma )(\phi _{n+1})$ 
since $\gamma [X_{i}]\in {\fl}(\gamma )(\phi_{i})$ 
for each $i\in [n]$, and ${\fl}(R^{\B}){\fl}(\gamma )(\phi_{1}),\ldots ,{\fl}(\gamma )(\phi _{n+1})$. 
\\ 
Thus $\emptyset \in {\fl}(\gamma )(\phi _{n+1})$ which is impossible.

\item  Obviously, $A\in \psi _{n+1}$.

\item If $X\in \psi _{n+1}$ and $X\subseteq Y$ then
clearly $Y\in \psi _{n+1}$.

\item  If $X',X''\in \psi _{n+1}$, then $\langle R^{\A } \rangle _{n+1}(X'_{1},\ldots ,X'_{n}) \subseteq X'$ and \\ 
$\langle R^{\A } \rangle _{n+1}(X''_{1},\ldots ,X''_{1}) \subseteq X''$ for some regular
$X'_{i},X''_{i} \in \theta _{i}$.  
\\ 
Then for every $i\in [n], X_{i}=X'_{i}\cap X'_{i}$ is a regular set in $\theta _{i}$ \\ 
and
$\langle R^{\A } \rangle _{n+1}(X_{1},\ldots ,X_{n}) \subseteq X'\cap X''$,
hence $X'\cap X''\in \psi _{n+1}$.
\end{enumerate}

Now, we are ready to show that $\theta _{i}\cup \psi _{i}$ is a
centered family of sets, i.e., that is has \emph{the finite intersection property}: every finite subfamily  has a non-empty intersection. 
 Again, the case $i=n+1$ is representative.
For that purpose, having already proved that $\theta _{n+1}$ and $\psi_{n+1}$ are both filters, and due to the observation $c)$ above, it is
enough to show that for every regular $X_{i}\in \theta _{i}, i\in [n+1]$,
\[
 X_{n+1}\cap \langle R^{\A } \rangle _{n+1}(X_{1},\ldots ,X_{n}) \neq \emptyset.
\]

Suppose otherwise.  Then 
$ \emptyset  = \gamma[X_{n+1}\cap \langle R^{\A } \rangle _{n+1}(X_{1},\ldots,X_{n})] = $
\\ 
$ \{\gamma (x)   :  x\in X_{n+1} \mbox{ and }  R^{\A }x_{1},... ,x_{n},x \mbox{ \small for some }x_{1} \in X_{1},...,x_{n}\in X_{n}\} = $

(again we use the fact that $X_{1},\ldots ,X_{n+1}$ are regular
sets)
\\ 
$ \{\gamma (x)   :  x\in X_{n+1}  \mbox{ \small and } 
R^{\B}\gamma (x_{1}),...,\gamma (x_{n}),\gamma (x)
 \mbox{ \small for } 
x_{1}\in X_{1},...,x_{n}\in X_{n}\} =$
\\ 
$\gamma [X_{n+1}]\cap \langle R^{\B} \rangle _{n+1}(\gamma [X_{1}],\ldots,\gamma [X_{n}]) \in {\fl}(\gamma )(\phi _{n+1})$, 
which is impossible.

Thus, $\theta _{n+1}\cup \psi _{n+1}$ is
centered.  The same holds for $\theta _{i}\cup \psi _{i}$,
for each $i \in [n]$.  Therefore the families
$$ \omega _{i} = \{X\subseteq A \  :   Y\cap Z \subseteq X\hbox{ for
some }Y\in \theta _{i}\hbox{ and }Z\in \psi _{i}\}$$
are filters on $A$.
We will prove that they satisfy (\ref{(7)}) and (\ref{(8)}) .

\smallskip
    Let us first prove (\ref{(7)}) for $i=n+1.$ If $W\in {\fl}(\gamma)(\phi _{n+1})$ then $\gamma [X]\subseteq W$ 
    for some $X\in \phi_{n+1}$.  
    Therefore $\gamma ^{-1}[\gamma [X]] \in \theta _{n+1}\subseteq \omega _{n+1}$, 
    hence $\gamma [X]=\gamma [\gamma^{-1}[\gamma [X]]] \in {\fl}(\gamma )(\omega _{n+1})$, 
    so $W\in {\fl}(\gamma )(\omega_{n+1})$.  For the other inclusion it suffices 
to show that $\gamma [Y\cap Z] \in {\fl}(\gamma )(\phi _{n+1})$ for every 
$Y\in \theta _{n+1}$ and $Z\in \psi _{n+1}$.  
It is enough to
consider a regular $Y$ and $Z=\langle R^{\A } \rangle _{n+1}(X_{1},\ldots,X_{n})$ where $X_{i}\in \theta _{i}$ are regular.  As we saw earlier,
in such a case
\\ 
$ \gamma [Y\cap \langle R^{\A } \rangle _{n+1}(X_{1},\ldots ,X_{n})] = \gamma [Y]\cap \langle R^{\B} \rangle _{n+1}(\gamma [X_{1}],\ldots ,\gamma[X_{n}]) \in {\fl}(\gamma )(\phi _{n+1}).  $
\\ 
    Thus ${\fl}(\gamma )(\omega _{n+1})={\fl}(\gamma )(\phi_{n+1})$ and likewise 
    ${\fl}(\gamma )(\omega _{i})={\fl}(\gamma)(\phi _{i})$ for $i\in [n]$.

\smallskip
 In order to prove (\ref{(8)}) we have to show that $R^{\A }_{i}(\omega _{1},\ldots ,\omega _{n+1})$ for $i\in [n+1])$.  
 Again, we consider the case $i=n+1.$ Let $Z_{1}\in \omega _{1},\ldots,Z_{n}\in \omega _{n}$. 
 We have to show that $\langle R^{\A } \rangle _{n+1}(Z_{1},\ldots ,Z_{n}) \in  \omega _{n+1}$.
It is enough to consider all $Z_{i}$ of the kind
$ Z_{i} = X_{i}\cap \langle R^{\A } \rangle _{i}(Y^{i}_{1},..,Y^{i}_{i-1},Y^{i}_{i+1},..,Y^{i}_{n+1})$,
    where $X_{i}\in \theta _{i}$ are regular and
$Y^{i}_{j}\in \theta _{j}$ are regular, too.  Let
$$
Y_{j} = Y^{1}_{j} \cap \ldots Y^{j-1}_{j} \cap  Y^{j+1}_{j} \cap \ldots Y^{n}_{j} \cap  X_{j},
$$
for each $j\in [n]$, and
$$
Y_{n+1} = Y^{1}_{n+1} \cap \ldots \cap  Y^{n}_{n+1}.
$$

 Then $Y_{j}$ is a regular set from $\theta _{j}$, due to
the observation $(e)$ and $Y_{j}\subseteq X_{j}$ for all $j\in [n]$.
For each $i\in [n]$ we denote
$$ W_{i} = X_{i} \cap \langle R^{\A } \rangle _{i}(Y_{1},..,Y_{i-1},Y_{i+1},..,Y_{n+1}).  $$

   We have that $W_{i}\in \omega _{i}$ and $W_{i}\subseteq Z_{i}$.
Therefore, it is enough to show that
$$
\langle R^{\A } \rangle _{n+1}(W_{1},\ldots,W_{n}) \in  \omega _{n+1}.
$$

By definition, $Y_{n+1}\cap \langle R^{\A } \rangle _{n+1}(Y_{1},\ldots,Y_{n}) \in  \omega _{n+1}$. 
So, if we show that
$$
Y_{n+1}\cap \langle R^{\A } \rangle _{n+1}(Y_{1},\ldots,Y_{n}) \subseteq  \langle R^{\A } \rangle _{n+1}(W_{1},\ldots,W_{n}),
$$
then we are done. The proof of that follows. 
If $y\in Y_{n+1}\cap\!\langle R^{\A } \rangle _{n+1}\!(Y_{1},\ldots ,Y_{n})$
then for some $y_{1}\in Y_{1},\ldots ,y_{n}\in Y_{n}, \ R^{\A }(y_{1},\ldots ,y_{n},y)$.  Then $y_{i}\in X_{i}$ since
$Y_{i}\subseteq X_{i}$, and $y_{i}\in \langle R^{\A } \rangle _{i}(Y_{1},..,Y_{i-1},Y_{i+1},..,Y_{n+1})$ since $y\in Y_{n+1}$.

Thus, $y_{i}\in W_{i}$, hence $y\in  \langle R^{\A } \rangle _{n+1}(W_{1},\ldots ,W_{n})$.
    So, the above inclusion is shown, hence $R^{\A }_{n+1}(\omega _{1},\ldots ,\omega _{n+1})$ is proved 
    and, likewise, $R^{\A }_{i}(\omega _{1},\ldots ,\omega _{n+1})$ holds
for each $i\in [n]$.

\medskip
Thus, (\ref{(7)}) and (\ref{(8)}) hold for $\omega _{1},\ldots,\omega _{n+1}$, which completes the case.

\medskip
    Now, it easily follows that ${\fp}(\gamma )$ is
a strong homomorphism, too.  For, if $\phi_{1},\ldots ,\phi_{n+1}$
are principal filters, $\phi_{i} = {\fl}[X_{i}], \ i\in [n+1]$, then
the filters $\theta _{i}, \psi _{i}$ and $\omega _{i}$ constructed as
above are principal filters, too.  Indeed, 
$$\theta _{i} = {\fl}[\gamma ^{-1}[\gamma [X_{i}]]],$$
$$\psi _{i} = {\fl}[\langle R^{\A } \rangle _{i}(\gamma^{-1}[\gamma [X_{1}]],..,\gamma ^{-1}[\gamma [X_{i-1}]],\gamma^{-1}[\gamma [X_{i+1}]],..,\gamma ^{-1}[\gamma [X_{n}]])],$$

    and $\omega _{i}$ is principal, since it is generated by the
intersection of the generating sets of these two principal filters.

    As for ${\uf}(\gamma )$, the beginning of the proof repeats,
mutatis mutandis, the one for ${\fl}(\gamma )$, but now assuming that $\phi_{1},\ldots ,\phi_{n+1}$ are ultrafilters. 
Thus, we have
constructed filters $\omega _{1},\ldots , \omega _{n+1}$ satisfying 
the analog of (\ref{(7)}) (with a benign abuse of notation, writing $\uf(\gamma)$ instead of 
$\fl(\gamma)$):
\begin{equation}
\label{(9)}
    {\uf}(\gamma )(\omega_{i}) = {\uf}(\gamma )(\phi_{i}), i\in [n+1],
\end{equation}
and (\ref{(8)}), hence its weakened version:
\begin{equation}
\label{(10)}
R^{\A }_{n+1}(\omega _{1},\ldots,\omega _{n+1}).
\end{equation}

We will show that 
$\omega _{1},\ldots ,\omega _{n+1}$ can be
extended to ultrafilters $U_{1},\ldots ,U_{n+1}$ with the same properties.  
(Note that (\ref{(10)}), applied to ultrafilters, is
equivalent, due to Proposition  \ref{1.2}, to the analog of (\ref{(8)}) :
${\uf}(R^{\A })(\omega _{1},\ldots ,\omega _{n+1})$.)
    For that we consider the family $\F$ of all
$(n+1)$-tuples $\langle F_{1},\ldots ,F_{n+1} \rangle $ of filters on $A$, such that
$\omega _{i}\subseteq F_{i}$ for each $i\in [n+1]$, and $F_{1},\ldots,F_{n+1}$,
substituted for $\omega _{1},\ldots ,\omega _{n+1}$, satisfy
(\ref{(9)}) and (\ref{(10)}).
The following hold for $\F$:
\begin{enumerate}

\item[(i)] $\F$ is non-empty;

\item[(ii)]  $\F$ is partially ordered by a coordinate-wise
inclusion:

    $\langle F'_{1},\ldots,F'_{n+1} \rangle  \subseteq \langle F''_{1},\ldots,F''_{n+1} \rangle $ iff 
    $F'_{i}\subseteq F''_{i}$ for all $i\in [n+1]$.

\item[(iii)]   $\F$ satisfies the condition of Zorn's lemma: every
ascending chain in $\F$ has an upper bound in $\F$.
Indeed, if $\left\{{\Fi}_{j}=\langle F^{j}_{1},\ldots ,F^{j}_{n+1} \rangle \right\}_{j\in \N}$ is a chain in $\F$, then

${\Fi}=\left\langle \bigcup_{j\in \N}F^{j}_{1},\ldots ,\bigcup_{j\in \N}F^{j}_{n+1}\right \rangle $
belongs to $\F$: it is a routine task to check that $\F$
satisfies (\ref{(9)}) and (\ref{(10)}).
\end{enumerate}

    Therefore, by Zorn's lemma, $\F$ has a maximal element
$\langle U_{1},\ldots ,U_{n+1} \rangle $.  We will prove that $U_{1},\ldots,U_{n+1}$ 
are ultrafilters on $A$.  Let us begin with $U_{n+1}$.
Suppose it is not an ultrafilter.  Then for some $Z\subseteq A, Z\not\in U_{n+1}$ and $A \setminus Z\not\in U_{n+1}$.  
Therefore $U'_{n+1} = \{Y\subseteq A \  :  X\cap Z \subseteq Y \mbox{ for some }
X\in U_{n+1}\}$ is a filter containing $U_{n+1}$.  Obviously, 
$U'_{n+1}$ satisfies (\ref{(10)}) for $\omega _{1}=U_{1},\ldots, \ \omega_{n}=U_{n},\omega _{n+1}=U'_{n+1}$.  
It also satisfies (\ref{(9)}). Clearly, ${\uf}(\gamma )(u_{n+1}) \subseteq {\uf}(\gamma )(U'_{n+1})$, 
hence these are equal, since ${\uf}(\gamma )(u_{n+1})$ is
an ultrafilter and ${\uf}(\gamma )(U'_{n+1})$ is a filter on $B$.
Thus, $\langle U_{1},\ldots ,U_{n},U'_{n+1} \rangle \in \F$ and is greater than
the maximal $\langle U_{1},\ldots ,U_{n+1} \rangle $, which is impossible.  
Therefore, $U_{n+1}$ is an ultrafilter.

    Now, consider $U_{i}$, for any $i\in [n]$.  Suppose $U_{i}$ is not
an ultrafilter.  Then for some $Z\subseteq A, Z\not\in U_{i}$ and
$A \setminus Z\not\in U_{i}$.  We will show that either $Y=Z$ or
$Y=A \setminus Z$ satisfies the following condition:
\begin{equation}
\label{(10a)}
\langle R^{\A } \rangle _{n+1}(X_{1},..X_{i-1},X_{i}\cap Y,..,X_{n}) \in  U_{n+1}
\end{equation}
for every $X_{i}\in U_{i}, \ i\in [n]$.

Assume the contrary. Then for some $X'_{j}\in U_{j}, \ j\in [n]$:
    $$ \langle R^{\A } \rangle _{n+1}(X'_{1},\ldots,X'_{i-1},X'_{i}\cap Z,\ldots,X'_{n}) \not\in U_{n+1}, $$
    and for some $X''_{j}\in U_{j}, \ j\in [n]$:
\[
    \langle R^{\A } \rangle _{n+1}(X''_{1},\ldots,X''_{i-1},X''_{i}\cap (A \setminus Z),\ldots,X''_{n}) \not\in U_{n+1}.
\]

 Let $X_{j} = X'_{j}\cap X''_{j}, \ j\in [n]$.
Then $X_{j}\in U_{j}$,

\[
 \langle R^{\A } \rangle _{n+1}(X_{1},\ldots,X_{i-1},X_{i}\cap Z,\ldots,X_{n}) \not\in U_{n+1}
\]
and
\[
 \langle R^{\A } \rangle _{n+1}(X_{1},\ldots,X_{i-1},X_{i}\cap (A \setminus Z),\ldots,X_{n}) \not\in U_{n+1},
\]

by monotonicity of $\langle R^{\A } \rangle _{n+1}$.
Therefore 
\\ 
$ \langle R^{\A } \rangle _{n+1}(X_{1},\ldots,X_{i-1},X_{i}\cap Z,\ldots,X_{n}) \cup 
$
\\ 
$
\langle R^{\A } \rangle _{n+1}(X_{1},\ldots,X_{i-1},X_{i}\cap (A \setminus
Z),\ldots,X_{n}) = $

$
\langle R^{\A } \rangle _{n+1}(X_{1},\ldots,X_{i-1},X_{i},\ldots,X_{n})$ \\ 
does not belong to $U_{n+1}$, which contradicts (\ref{(10)}).

    Thus, condition (\ref{(10a)})  holds either for $Z$ or for $A \setminus Z$; assume
it holds for $Z$.  Then we consider the filter $U'_{i} = \{Y\subseteq A \  :  X\cap Z \subseteq Y$ 
for some $X\in U_{i}\}$.  Like before, we show that 
${\uf}(\gamma )(U'_{i}) = {\uf}(\gamma )(u_{i})$.  Thus, we have constructed an $(n+1)$-tuple
$\langle U_{1},\ldots,U'_{i},\ldots,U_{n+1} \rangle \in \F$, greater than
$\langle U_{1},\ldots ,U_{n+1} \rangle $ which contradicts  the maximality of the
latter.  Hence, $U_{i}$ is an ultrafilter.

\medskip
Thus, eventually we have constructed ultrafilters $U_{1},\ldots,U_{n+1}$ satisfying (\ref{(9)}) and (\ref{(10)}) and thus have proved
that ${\uf(\gamma )}$ is a strong homomorphism.

This completes the proof of the theorem.
\end{proof}

\begin{corollary} \label{3.4}
    If $\gamma :~\A ~\rightarrow ~\B$ is a bounded
homomorphism then ${\fl}(\gamma )$, ${\fp}(\gamma)$, and ${\uf}(\gamma )$ are bounded homomorphisms.
\end{corollary}

%\medskip
\begin{proof}
    A slight modification of the previous proof.  Let us begin with
${\fl}(\gamma )$.  Let $R$ be an $n+1$-ary relational symbol and
$\phi_{1},\ldots ,\phi_{n+1}$ be filters on A.  Let us choose any $j\in [n+1]$,
say $j=1.$ We must show that if ${\fl}(R^{\B})({\fl}(\gamma)(\phi_{1}),\ldots ,{\fl}(\gamma )(\phi _{n+1}))$ 
then there exist filters $\omega _{1},\ldots ,\omega _{n+1}$ on A, such that $\omega_{1}=\phi_{1}$ 
and the conditions (\ref{(7)}) and (\ref{(8)}) hold.
Again, we
construct the filters $\theta _{2},\ldots ,\theta _{n+1}$ as in the
previous proof; then we define $\psi _{2},\ldots ,\psi _{n+1}$ as
before, but let $X_{1}$ be any set from $\phi_{1}$.  The crucial point
here is that the property $f)$ from the previous proof remains true
for arbitrary $X_{1}\in \phi_{1}$, due to the fact that $\gamma $ is
bounded.  Now, choose $\omega _{1}=\phi_{1}$ and $\omega _{2},\ldots,\omega _{n+1}$ as before. 
Everything further goes the same way, until
we reach the point where (\ref{(8)}) is being proved.  The proof for 
$R^{\A }_{1}(\omega _{1},\ldots ,\omega _{n+1})$ remains
unchanged, since for each $i=2,\ldots, n+1$, every regular set from
$\theta_{i}$ belongs to $\phi_{i}$, too, and hence 
$Y_{1}\cap \langle R^{\A } \rangle _{1}(Y_{2},\ldots ,Y_{n+1}) \in \omega _{1}$.  
As for
$R^{\A }_{i}(\omega _{1},\ldots ,\omega _{n+1}), \
i=2,\ldots ,n+1$, the only difference in this proof is that 
$Z_{1}\in \phi_{1}$ is arbitrary, $Y_{1}$ is taken to be 
$Y^{2}_{1}\cap \ldots \cap Y^{n+1}_{1}\cap Z_{1}$, and $W_{1}$ is $Y_{1}$.

    The proof is easily amended for ${\fp}(\gamma )$;  
for ${\uf}(\gamma )$ it is practically the same.
\end{proof}

%\medskip
    Now, let $\A$ be a substructure of $\B$.  Then the
inclusion map 
$\iota _{\A }$ of $\A$ is an isomorphic embedding
of $\A$ into $\B$.  Therefore, due to Theorem \ref{3.2}, it is
lifted to isomorphic embeddings
$$ {\fl}(\iota _{\A }): {\Fi}(\A) \rightarrow {\Fi}(\B), \ 
 {\fp}(\iota_\A ): {\Fi}_{\p}(\A) \rightarrow {\Fp}(\B),  \ 
\mbox{and} \ 
    {\uf}(\iota_{\A }): {\U}(\A)
\rightarrow {\U}(\B)$$
defined (according to prop.  \ref{3.1}) respectively by:
$$ {\fl}(\iota _{\A })(\phi ) = \{Y\subseteq \dom(\B)  :   X\subseteq Y\hbox{ for some }X\in \phi \}, $$
$$ {\fp}(\iota_\A )(f_{\A }[Z]) = \{Y\subseteq \dom(\B) \  :  X\subseteq Y\hbox{ for some }X\in {\Fi}_{\A }[Z]\} = {\Fi}_{\B}[Z], $$
 $$ {\uf}(\iota_{\A })(u) = \{Y\subseteq \dom(\B) \  :  X\subseteq Y\hbox{ for some }X\in u\}.  $$

\medskip
In particular, the diagram on Figure \ref{fig2} where $\gamma = \iota _{\A }$ is commutative.

%%%%%%%%%%%%%%%%%%%%%%%%%%%%%
\section{Filter and ultrafilter extensions of congruences}
\label{sec:cong}

    Let $\A$ be a structure with $\dom(\A) =A$ and $\theta$ be
a binary relation in $\A$.  Then we define a binary relation
${\fl[\theta ]}$ in ${\Fi}(\A)$ as follows:
$$\phi_{1}{\fl [\theta ]\phi }_{2}$$
if
    $$\hbox{ for every } X\subseteq A, \ \theta [X]\in \phi_{1}\hbox{ iff }\theta [X]\in \phi _{2},$$
where $\theta [X] = \{y\in A \  :   x\theta y$ for some $x\in X\}$.

    The restriction of ${\fl [\theta ]}$ on ${\Fp}(\A)$ will be denoted by 
    ${\fp}{[\theta ]}$ 
    and the one on ${\U}(\A)$ by ${\uf[\theta ]}$.
    Note that ${\fl}[X_{1}] {\fp}[\theta] \fl[X_{2}]$ if and only if $\theta [X_{1}] = \theta [X_{2}]$.

\begin{proposition}
    Let $\theta $ be a congruence in $\A$ and
$\eta _{\theta }$ be the canonical homomorphism of $\A$ onto
$\A /\theta $.  Then

\begin{enumerate}
\item    ${\fl [\theta ]}$ is the kernel congruence of 
${\fl}(\eta_{\theta }): {\Fi}(\A) \rightarrow {\Fi}(\A /\theta )$.

\item     ${\fp}{[\theta ]}$ is the kernel
congruence of ${\fp}(\eta_{\theta }): {\Fi}_{\p}(\A) \rightarrow {\Fp}(\A /\theta ). $

\item     ${\uf[\theta ]}$ is the kernel congruence of ${\uf}(\eta_{\theta }): {\U}(\A) \rightarrow {\U}(\A /\theta )$.
\end{enumerate}
\end{proposition}

%\medskip
\begin{proof}
By definition, for every $\phi \in {\Fi}(\A)$,
 $$ {\fl}(\eta _{\theta })(\phi ) = \{Y/\theta \  :  X/\theta \subseteq Y/\theta \hbox{ for some }X\in \phi \}.  $$

    Let us observe that $X/\theta \subseteq Y/\theta $ iff
$X \subseteq \theta [Y]$.  Therefore
    ${\fl}(\eta _{\theta })(\phi ) = \{Y/\theta \  :  \theta [Y]\in \phi \}$.
Then, obviously $\phi_{1}{\fl [\theta ]\phi }_{2}$
iff ${\fl}(\eta _{\theta })(\phi _{1}) = {\fl}(\eta _{\theta})(\phi _{2})$.

(2) and (3) are analogous.
\end{proof}

\begin{corollary} \label{4.2}~

\begin{enumerate}
\item  ${\Fi}(\A)/{\fl [\theta ] \cong {\Fi}(\A }/\theta )$.

\item  $    {\Fp}(\A)/{\fp}[\theta ] \cong {\Fp}(\A /\theta )$.

\item  $    {\U}(\A)/{\uf[\theta ] \cong \U(\A }/\theta )$.
\end{enumerate}
\end{corollary}

%\medskip
\begin{proof}
    $\eta _{\theta }$ is a strong surjective homomorphism,
hence ${\fl}(\eta _{\theta }), f_{{\p}}(\eta_{\theta
})$ and ${\uf}(\eta_{\theta })$ are strong surjective
homomorphisms.  Therefore, by the Homomorphism theorem, there is an
isomorphism $\mu $ such that the diagram on Figure \ref{fig3} is commutative. 
Likewise for the principal~filter and ultrafilter extensions.
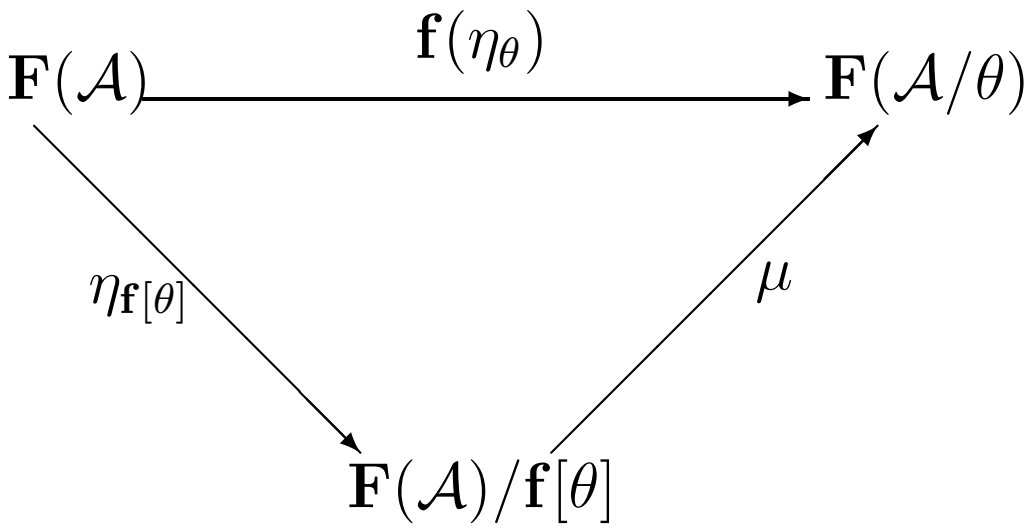
\begin{figure}[htb]
\begin{center}

\setlength{\unitlength}{9mm}

\begin{picture}(7,4)

\put(0,3){${\Fi}(\A)$}

\put(1,3){\vector(1,0){4.9}}
\put(3,3.3){${\fl}(\eta_{\theta})$}

\put(0.2,2.8){\vector(1,-1){2.4}}
\put(0.6,1.5){$\eta_{{\fl}[\theta]}$}

\put(6,3){${\Fi}(\A /\theta)$}

\put(2.5,0){${\Fi}(\A)/{\fl}[\theta]$}
\put(4,0.4){\vector(1,1){2.4}}
\put(5.5,1.6){$\mu$}
\end{picture}

\end{center}
\caption{Commuting congruences and filter extensions.}
\label{fig3} 
\end{figure}

\end{proof}

\begin{figure}[htb]
\begin{center}

\setlength{\unitlength}{9mm}

\begin{picture}(14,8)

\put(5,7){$\A$}

\put(5.5,7){\vector(1,0){7.3}}
\put(8.5,7.3){${\gamma}$}

\put(5.4,6.9){\vector(2,-1){3.5}}
\put(6.5,6){${\eta_{\theta}}$}

\put(5.2,6.8){\vector(0,-1){3.4}}
\put(4.5,5){${\epsilon_\A }$}

\put(13,7){$\B$}
\put(13.2,6.8){\vector(0,-1){3.4}}
\put(13.5,5){${\epsilon_\B}$}

\put(9,5){$\A /\theta$}

\put(9.5,4.8){\vector(0,-1){3.4}}
\put(9.7,4){${\epsilon_{\A /\theta}}$}

\put(9.8,5.3){\vector(2,1){3.1}}
\put(11.4,5.8){${\nu}$}

\put(5,3){${\U}(\A)$}

\put(6,3){\vector(1,0){6.9}}
\put(8,3.3){${\uf}(\gamma)$}

\put(5.7,2.8){\vector(2,-1){3.1}}
\put(5.8,2){${{\uf}(\eta_{\theta})}$}

\put(5,2.8){\vector(-2,-1){2.9}}
\put(2.3,2){${\eta_{{\uf}[\theta]}}$}

\put(13,3){${\U}(\B)$}

\put(1,1){${\U}(\A)/{\uf}[\theta]$}

\put(3,1){\vector(1,0){5.9}}
\put(5,1.2){${\mu}$}

\put(9,1){${\U}(\A /\theta)$}
\put(10,1.4){\vector(2,1){3}}
\put(11.4,1.8){${\uf}(\nu)$}
\end{picture}
\end{center}
\caption{Ultrafilter extensions of mappings and congruences.}
\label{fig4} 
\end{figure}
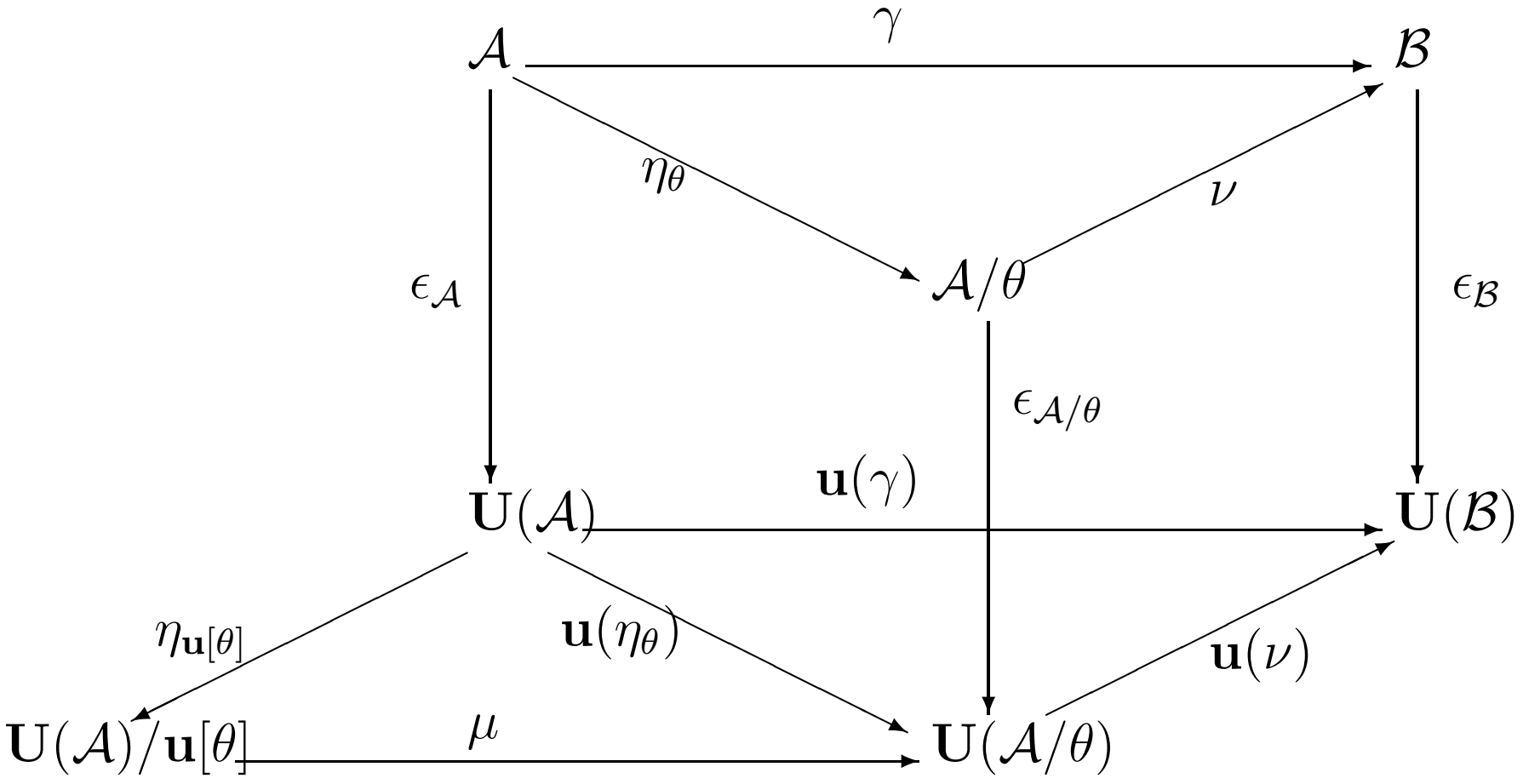

Let us now combine the results from this and the previous
section.  
Let $\gamma : \A \rightarrow \B$ be a homomorphism with a kernel congruence
$\theta $.  Then the 
diagram on Figure \ref{fig4}  is commutative.

%fig4 

Likewise for the filter and principal~filter extensions.

%%%%%%%%%%%%%%%%%%%%%%%%%%%%%%
\section{Filter and ultrafilter extensions of direct products}
\label{sec:prod}

    Let $\{\A _{i}\}_{i\in I}$ be a family of structures of the
same signature $\sigma $ and let $\A  = \prod_{i\in I} \A _{i}$. 
For every $i\in I$, let $\pi _{i}$ be the projecting
homomorphism of $\A$ onto $\A _{i}$.  Then for every $i\in
I$, the diagram on Figure \ref{fig5} 
 is commutative, where ${\uf}(\pi_{i})$ are surjective homomorphisms:

%fig5
\begin{figure}[htb]
\begin{center}

\setlength{\unitlength}{9mm}

\begin{picture}(7,4)

\put(1,3){$\A$}

\put(1.4,3){\vector(1,0){4.5}}
\put(3.5,3.3){${\pi_{i}}$}

\put(1.2,2.8){\vector(0,-1){2.5}}
\put(0.7,1.5){${\epsilon_\A }$}

\put(6,3){$\A _{i}$}
\put(6.2,2.8){\vector(0,-1){2.5}}
\put(6.4,1.5){${\epsilon_{\A _{i}}}$}

\put(1,0){${\U}(\A)$}
\put(2,0){\vector(1,0){4}}
\put(3.3,0.3){${{\uf}(\pi_{i})}$}

\put(6,0){${\U}(\A _{i})$}
\end{picture}
\end{center}
\caption{Commuting ultrafilter extensions and projections.}
\label{fig5} 
\end{figure}
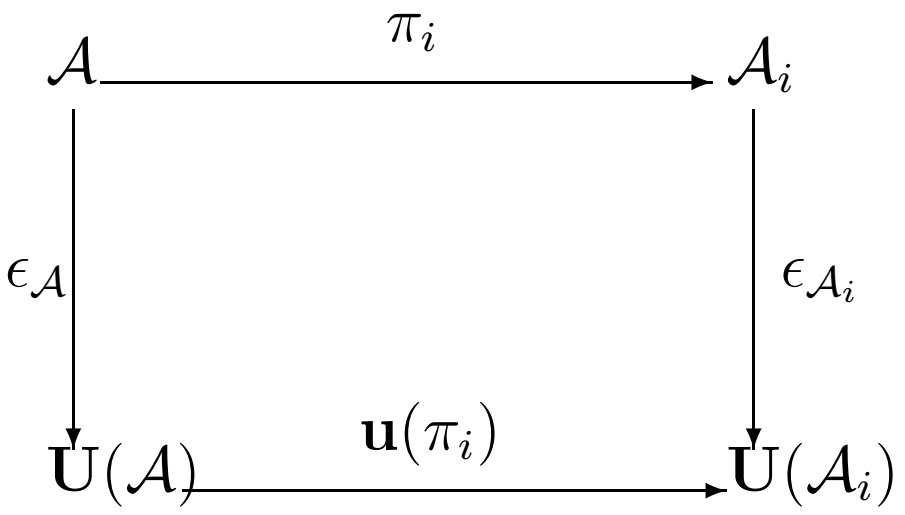

\begin{figure}[htb]
\begin{center}

\setlength{\unitlength}{9mm}

\begin{picture}(8,4)

\put(0,3){${\U}(\A)$}

\put(1,3){\vector(1,0){5.9}}
\put(3,3.3){${\uf}(\pi_{i})$}

\put(0.3,2.8){\vector(1,-1){2.4}}
\put(1,1.5){$\gamma_{\uf}$}

\put(7,3){${\U}(\A _{i})$}

\put(2.7,0){$\prod_{i\in I}{\U}(\A _{i})$}
\put(4.6,0.4){\vector(1,1){2.4}}
\put(6,1.5){$\pi_{i}^{'}$}

\end{picture}
\end{center}
\caption{Commuting ultrafilter extensions and products.}
\label{fig6} 
\end{figure}
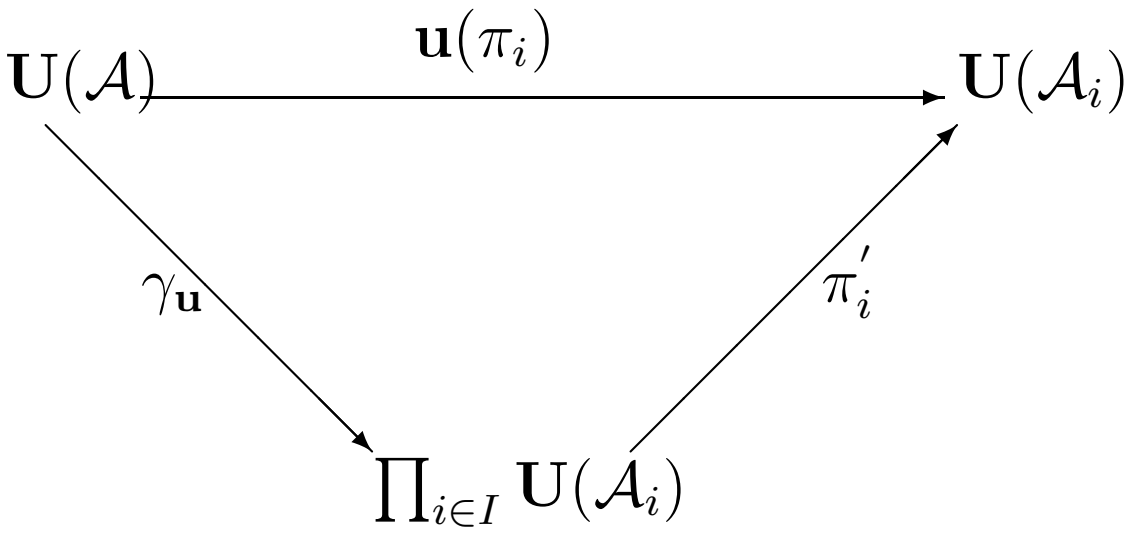

Therefore, by the universal property of the direct
products, there exists a homomorphism $\gamma _{{\uf}}: {\U}(\A) \rightarrow \prod_{i\in I} {\U}(\A _{i})$,
such that the 
diagram on Figure \ref{fig6} is commutative (where $\pi_{i}^{'}$ is the corresponding projection).

%fig6
%\bigskip

Likewise, there exist homomorphisms
$$ \gamma _{{\fl}}: {\Fi}(\A) \rightarrow 
\prod_{i\in I} {\Fi}(\A _{i}) \ \ \hbox{ and }\ \ \gamma _{{\pf}}: 
{\Fi}_{{\p}}(\A) \rightarrow \prod_{i\in I} {\Fi}_{\p}({\A}_{i}) $$

    which make the corresponding diagrams commutative.  In
fact, $\gamma _{{\pf}}$ is a restriction of $\gamma _{{\fl}}$ to
${\Fp}(\A)$.

\begin{theorem} \label{5.1}
    The homomorphisms $\gamma _{{\fl}}$ and $\gamma_{{\pf}}$ are retractions:  
    there exist homomorphisms
$\delta _{{\fl}}\!:\! \prod_{i\in I} {\Fi}(\A _{i})\!\rightarrow\! {\Fi}(\A)$  and  
$\delta _{{\pf}}\!:\! \prod_{i\in I} {\Fp}(\A _{i}) \!\rightarrow\! {\Fp}(\A)$, 
\\ 
such that $\gamma_{{\fl}}\delta _{{\fl}}$ is the identity of 
$\prod_{i\in I}  {\Fi}(\A _{i})$ and likewise for 
$\gamma _{{\pf}}\delta_{{\pf}}$.
\end{theorem}

%\medskip
\begin{proof}
    Let $ \dom(\A) = A, \ \dom(\A _{i}) = A_{i}, \ \Pp = \prod_{i\in I}  {\Fi}(\A _{i})$, and $\dom(\Pp)= P$.
    Take any $g \in P$, where $g:~I~\rightarrow ~\bigcup_{i\in I}  {\Fi}(\A _{i})$ is such that 
    $g(i) \in {\Fi}(\A _{i})$ \ for each $i\in I$.  Put
$$ \delta _{{\fl}}(g) = \left\{Y\subseteq A\  :  \prod_{i\in I} Z(i)
\subseteq Y\hbox{ for some }Z \in \prod_{i\in I} g(i) \right\}.  $$

 First, we will check that $\delta _{{\fl}}(g)$ is a filter on A.

\begin{enumerate}
\item $\emptyset \not\in \delta _{{\fl}}(g)$ since 
$\prod_{i\in I} Z(i) = \emptyset $ iff $Z(i) = \emptyset $ for some $i\in
I$ (by AC), but $Z(i)$ is non-empty since it belongs to the filter
$g(i)$.

\item $    A_{i}\in g(i)$ for every $i\in I$, hence
$A=\prod_{i\in I} A_{i} \in \delta _{{\fl}}(g)$.

\item Clearly, $\delta _{{\fl}}(g)$ is closed under
supersets.

\item Let $Y_{1},Y_{2} \in \delta _{{\fl}}(g)$.  Then
for some $Z_{1},Z_{2} \in \prod_{i\in I} g(i), \ \prod_{i\in I} Z_{1}(i)
\subseteq ~Y_{1}$ and $\prod_{i\in I} Z_{2}(i)
\subseteq ~Y_{2}$.  Then $\prod_{i\in I} Z_{1}(i)\cap Z_{2}(i)
\subseteq Y_{1}\cap Y_{2}$ and $Z_{1}(i)\cap Z_{2}(i) \in g(i)$ for
every $i\in I$.  Hence $Y_{1}\cap Y_{2} \in \delta _{{\fl}}(g)$.
\end{enumerate}

Now, we will show that $\gamma _{{\fl}}(\delta _{{\fl}}(g)) = g$.

 Let $j\in I$ and $X\in g(j)$.  Further, let $Z\in \prod_{i\in I} Z(i)$ be defined by
\[ Z(i) = \left\{ \begin{array}{ll}
    X & \mbox{if} \ \ i=j, \\
    A_{i} & \mbox{if} \ \ i\neq j.
    \end{array}
    \right. \]

Then $\prod_{i\in I} Z(i) \in \delta _{{\fl}}(g).  $
Note that, due to the latter diagram above,
    $ \gamma _{{\fl}}(\delta _{{\fl}}(g))(j) = {\fl}(\pi_{j})(\delta _{{\fl}}(g))$.
 Therefore $X = Z(j) = \pi _{j}[\prod_{i\in I} Z(i)] \in \gamma _{{\fl}}(\delta _{{\fl}}(g))(j)$.
    Thus $g(j) \subseteq \gamma _{{\fl}}(\delta _{{\fl}}(g))(j)$.

    For the converse inclusion, let $X\in \gamma _{{\fl}}(\delta_{{\fl}}(g))(j)$.  
    Then $\pi _{j}[Y] \subseteq X$ for some $Y\in \delta _{{\fl}}(g)$.  
    Hence, for some $Z \in \prod_{i\in I} g(i), \ Y$ contains 
    $\pi _{j}(\prod_{i\in I} Z(i)) = Z(j) \in g(j)$. Thus, $X\in g(j)$.

    Therefore $\gamma _{{\fl}}(\delta _{{\fl}}(g))(j) = g(j)$ for every $j\in I$, hence 
    $\gamma _{{\fl}}(\delta_{{\fl}}(g))= g$.

\medskip
    Finally, it remains to be proved that $\delta _{{\fl}}$ is a homomorphism.

\medskip
a) Let $F$ be an $n$-ary functional symbol and $g_{1},\ldots,g_{n}\in \Pp$.  
Then we must check that
$$ \delta _{{\fl}}(F^{\Pp}(g_{1},\ldots ,g_{n})) = {\fl}(F^{\A })(\delta _{{\fl}}(g_{1}),\ldots ,\delta _{{\fl}}(g_{n})).  $$
The key observation to be used is that for
every $i\in I, j\in [n]$, and $X^{i}_{j}\in \A _{i}$:

    $$ \prod_{i\in I} F^{\A i}[X^{i}_{1},\ldots ,X^{i}_{n}]
 = F^{\A }\left[\prod_{i\in I} X^{i}_{1},\ldots,\prod_{i\in I}  X^{i}_{n}\right]. $$

The verification of this is routine.

Now, $F^{\Pp}(g_{1},\ldots,g_{n})(i) = {\fl}(F^{\A i})(g_{1}(i),\ldots ,g_{n}(i)) = $
\\ 
$\{Y_{i}\subseteq A_{i} \  :  F^{\A i}[X^{i}_{1},\ldots,X^{i}_{n}]\subseteq Y_{i}\hbox{ 
for some }X^{i}_{j}\in g_{j}(i), j\in [n]\}$.

Then $\delta _{{\fl}}(F^{\Pp}(g_{1},\ldots ,g_{n})) =$ \\ 
$ \{Y\subseteq A :  \prod_{i\in I} F^{\A i}[X_{1}(i),...,X_{n}(i)] \subseteq Y  
\mbox{ for }X_{j}\in \prod_{i\in I} g_{j}(i), j\in [n] \} = $
\\
%\noindent 
$ \{Y\!\subseteq A\! :\! F^{\A }[\prod_{i\in I} X_{1}(i)\},...,\prod_{i\in I} X_{n}(i)]\subseteq Y 
\, \mbox{for}\, X_{j}\in \prod_{i\in I} g_{j}(i), j\in [n] \} = $
\\
%\noindent 
$ \{Y\subseteq A\  :   F^{\A }[X_{1},\ldots ,X_{n}]
\subseteq Y\hbox{ for some }X_{j}\in \delta _{{\fl}}(g_{j}), j\in [n] \} = $
\\
%\noindent 
$ {\fl}(F^{\A })(\delta _{{\fl}}(g_{1}),\ldots ,\delta _{{\fl}}(g_{n}))$.

\medskip
b)  Let $R$ be an $n+1$-ary relational symbol and $g_{1},\ldots,g_{n+1}\in \Pp$.  \

We must verify that
$$ R^{\Pp}(g_{1},\ldots ,g_{n+1}) \ \hbox{ implies } \ {\fl}(R^{\A })(\delta _{{\fl}}(g_{1}),\ldots ,\delta _{{\fl}}(g_{n+1})).  $$

Suppose $R^{\Pp}(g_{1},\ldots ,g_{n+1})$.  
We will show that 
$R^{\A }_{j}(\delta _{{\fl}}(g_{1}),\ldots,\delta _{{\fl}}(g_{n+1}))$ for every $j\in [n+1]$.  
As usual, we consider the typical case of $j=n+1.$ Let $Z_{1}\in \delta _{{\fl}}(g_{1}),\ldots ,Z_{n}\in \delta _{{\fl}}(g_{n})$.  
We must prove that
$$
\langle R^{\A } \rangle _{n+1}(Z_{1},\ldots,Z_{n}) \in  \delta _{{\fl}}(g_{n+1}).
$$

    By definition of $\delta _{{\fl}}$, for each $j\in [n]$ there exists 
    $X_{j}\in \prod_{i\in I} g_{j}(i))$ such that
$\prod_{i\in I} X_{j}(i) \subseteq Z_{j}$.
    For any $i\in I, \ R^{\Pp}(g_{1},\ldots ,g_{n+1})$ implies \\ 
${\fl}(R^{\A i})(g_{1}(i),\ldots ,g_{n+1}(i))$, hence
$R^{\A i}_{n+1}(g_{1}(i),\ldots ,g_{n+1}(i))$.

Therefore
$\langle R^{\A } \rangle _{n+1}(X_{1}(i),\ldots ,X_{n}(i)) \in g_{n+1}(i)$.  
We put for every $i\in I$:
$$
Y_{i} = \langle R^{\A } \rangle _{n+1}(X_{1}(i),\ldots,X_{n}(i)).
$$

Now, it is sufficient to show that
$$
\prod_{i\in I} Y_{i} \subseteq  \langle R^{\A } \rangle _{n+1}(Z_{1},\ldots,Z_{n}),
$$

Let $x\in \prod_{i\in I} Y_{i}$.  Then $x(i)\in Y_{i}$, hence
$R^{\A _{i}}(x^{i}_{1},\ldots ,x^{i}_{n},x(i))$ for some
$x^{i}_{1} \in X_{1}(i), \ldots, x^{i}_{n}$ $\in X_{n}(i)$, by the
definition of $Y_{i}$.  We define $x_{1},\ldots ,x_{n}\in A$ as
follows: $x_{j}(i) = x^{i}_{j}$.  
Then $x_{j}\in \prod_{i\in I} X_{j}(i) \subseteq Z_{j}$ and 
$R^{\A }(x_{1},\ldots,x_{n},x)$.  Thus, $x \in \langle R^{\A } \rangle _{n+1}(Z_{1},\ldots ,Z_{n})$,
hence the above inclusion holds.  The proof for $\gamma _{{\fl}}$ is completed.

    As for $\gamma _{{\pf}}$, it suffices to notice that if 
    $g\in \prod_{i\in I} {\Fp}(\A _{i})$, i.e.
$g(i) = {\fl}[X_{i}]$ for some $X_{i}\subseteq A_{i}, i\in I$, 
then $\delta _{{\fl}}(g) = {\fl}[\prod_{i\in I} X_{i}]$, hence
$\delta _{{\fl}}(g) \in {\Fi}_{\p}(\A _{i})$.  
Thus, we can choose $\delta _{{\pf}}$ to be the restriction
of $\delta _{{\fl}}$ to $\prod_{i\in I} {\Fp}(\A _{i})$.
\end{proof}

\begin{corollary} \label{5.2}~

\begin{enumerate}
\item $\gamma _{{\fl}}$ and $\gamma _{{\pf}}$ are
strong surjective homomorphisms.

\item     $\delta _{{\fl}}$ and $\delta _{{\pf}}$ are
isomorphic embeddings.
\end{enumerate}
\end{corollary}

\begin{corollary} \label{5.3}
The homomorphism $\gamma _{{\uf}}$ is surjective.
\end{corollary}

\medskip
\begin{proof}
    For every $g \in \prod_{i\in I} {\U}(\A _{i})$, 
    the filter $\delta _{{\fl}}(g)$ is contained in some
ultrafilter $u$ on $A$.  As in the proof of Theorem \ref{5.1} we show that
$g(i) \subseteq \gamma _{{\uf}}(u)(i)$, whence $g(i) = \gamma _{{\uf}}(u)(i)$ 
since both sides are ultrafilters on $\A _{i}$.  
This holds for every $i\in I$, hence $g = \gamma _{{\uf}}(u)$.
\end{proof}

%%%%%%%%%%%%%%%%%%%%%%%%%%%%%%%%%
\section{Some logical aspects of filter and ultrafilter extensions and power structures}
\label{sec:ident}

Here I will discuss two logic-related aspects of filter and ultrafilter extensions: preservation of identities (valid atomic formulae) 
 from the underlying structures to their extensions and relations with monadic second-order (MSO)  interpretations of structures.

%%%%%%%%%%%%%%%%%%%%%%
\subsection{Identities preserved in filter extensions}
\label{subsec:ident}

Recall that $\sigma $  is an arbitrarily fixed signature containing
the equality symbol =.

\begin{definition}
   An \defstyle{atomic formula} (in the signature $\sigma $) is a formula of
the type
    $$R(t_{1}(v_{1},\ldots ,v_{n}),\ldots ,t_{m}(v_{1},\ldots,v_{n})),$$
where $R$ is a relational symbol of $\sigma $ and
$t_{1},\ldots ,t_{m}$ are terms in $\sigma $.  An atomic formula of
$\sigma $ is an \defstyle{identity} in a structure $\A$ of $\sigma $
if it is valid in $\A$ , i.e.  every assignment of values in $\A$ to 
the variables of the formula yields a true assertion in
$\A$.

\end{definition}

\begin{lemma} \label{6.1}
If $\A$ is a structure of $\sigma $ and
$T(v_{1},\ldots ,v_{n})$ is a term in $\sigma $, representing the
function $T^{\A }$ in $\A$, then:

\begin{enumerate}

\item for every $\phi_{1},\ldots ,\phi_{n}\in {\Fi}(\A)$, \ 
$
{\fl}(T^{\A })(\phi _{1},\ldots ,\phi_{n}) = \\ 
\{Y\subseteq \dom(\A) \  :  T^{\A }[X_{1},\ldots ,X_{n}] \subseteq Y\hbox{ for some }X_{j}\in \phi_{j}, \ j\in [n]\}.  $

\item    for every non-empty $X_{1},\ldots ,X_{n} \subseteq \dom(\A)$,
$$
{\fl}(T^{\A })(\fl[X_{1}],\ldots,{\fl}[X_{n}]) = {\fl}[T^{\A }[X_{1},\ldots,X_{n}]].
$$
\end{enumerate}

\end{lemma}

\medskip
\begin{proof}
~ 

\begin{enumerate}

\item By induction on $T$, using Proposition \ref{1.4}.

\item Follows from (1).
\end{enumerate}

\end{proof}

    \begin{theorem} \label{6.2}
    Let $\A$ be a $\sigma$-structure, 
$T_{1}(v_{1},\ldots ,v_{n}),\ldots ,T_{m+1}(v_{1},\ldots ,v_{n})$ be
terms in $\sigma$, and $R$ be an $(m+1)$-ary relational symbol of $\sigma$.  
Then the formula 
\begin{equation}
R(T_{1}(v_{1},\ldots
,v_{n}),\ldots
,T_{m+1}(v_{1},\ldots
,v_{n}))
\label{(11)}
\end{equation}
is an  identity  in ${\Fi}(\A)$ if and only if it is an identity in ${\Fi}_{{\p}}(\A)$.
\end{theorem}

\medskip
\begin{proof}
    Every identity in ${\Fi}(\A)$ holds in its substructure ${\Fp}(\A)$.

Conversely, suppose (\ref{(11)}) is an identity in ${\Fp}(\A)$ and $\phi_{1},\ldots ,\phi_{n}\in {\Fi}(\A)$.  
Let us denote for each $i\in [m+1]$:
$$\psi _{i} = T^{{\Fi}(\A)}_{i}(\phi_{1},\ldots ,\phi_{n}) = {\fl}(T^{\A }_{i})(\phi _{1},\ldots ,\phi_{n}).$$

In order to show $R^{{\Fi}(\A)}(\psi _{1},\ldots,\psi _{m+1})$, i.e.  ${\fl}(R^{\A })(\psi _{1},\ldots,\psi _{m+1})$, 
we will prove that
$R^{\A }_{m+1}(\psi _{1},\ldots ,\psi _{m+1})$
holds; the other cases are analogous.

Let $X_{1}\in \psi _{1},\ldots ,X_{m}\in \psi _{m}$.  Then $T^{\A }_{1}[Y^{1}_{1},\ldots ,Y^{1}_{n}] \subseteq X_{1}$ for some
$Y^{1}_{j}\in \phi_{j}, j\in [n], \ldots$,  $T^{\A }_{m}[Y^{m}_{1},\ldots ,Y^{m}_{n}] \subseteq X_{m}$ for some
$Y^{m}_{j}\in \phi_{j}, j\in [n]$. Let
$$
Y_{1} = Y^{1}_{1}\cap \ldots \cap Y^{m}_{1},\ldots, \ Y_{n} = Y^{1}_{n}\cap \ldots \cap Y^{m}_{n}.
$$
    Then $Y_{j}\in \phi_{j}$ for each $j\in [n]$ and $T^{\A }_{1}[Y_{1},... ,Y_{n}] \subseteq X_{1},..., \ T^{\A }_{m}[Y_{1},... ,Y_{n}] \subseteq X_{m}$. 
Moreover, $T^{\A }_{m+1}[Y_{1},\ldots ,Y_{n}] \in \psi _{m+1}$ and
\\
${\fp}(R^{\A })({\fl}(T^{\A }_{1})(\fl [Y_{1}],\ldots ,{\fl}[Y_{n}]),\ldots ,{\fl}(T^{\A }_{m+1})(\fl[Y_{1}],... ,{\fl}[Y_{n}])),$
\\ 
i.e. 
${\fp}(R^{\A })({\fl}[T^{\A }_{1}[Y_{1},\ldots ,Y_{n}]],\ldots ,{\fl}[T^{\A }_{m+1}[Y_{1},\ldots ,Y_{n}]])$
\\
 holds, due to Lemma \ref{6.1}.
  Therefore: 
  \medskip 
  
 \noindent $ T^{\A }_{m+1}[Y_{1},\ldots ,Y_{n}] \subseteq$
\\ 
$ \langle R^{\A } \rangle _{m+1}(T^{\A }_{1}[Y_{1},\ldots,
Y_{n}],\ldots ,T^{\A }_{m}[Y_{1},\ldots ,Y_{n}]) \subseteq$
\\ 
$ \langle R^{\A } \rangle _{m+1}(X_{1},\ldots,X_{m})$,
\\
hence $\langle R^{\A } \rangle _{m+1}(X_{1},\ldots,X_{m}) \in \psi _{m+1}$.
\end{proof}

\begin{corollary}
    For every structure $\A$, the structures ${\Fi}(\A),
{\Fp}(\A)$ and ${\pset}^{+} (\A)$ satisfy the
same identities.
\end{corollary}

%\medskip
\begin{proof}
Follows immediately from Theorem  \ref{6.2} and  Proposition  \ref{2.1}.
\end{proof}

Using this corollary and applying results about power structures from
\cite{GratzerWhitney84} and \cite{GratzerLakser88}, we can now describe the
identities of ${\Fi}(\A)$ in terms of those of $\A$.

\begin{definition} \cite{GratzerWhitney84}
    A term is \defstyle{ linear} if every variable occurs at most once
in it.  An atomic formula $R(T^{*}_{1},\ldots ,T^{*}_{m})$ is a \defstyle{
linearization} of the atomic formula $R(T_{1},\ldots ,T_{m})$ if
$T^{*}_{1},\ldots ,T^{*}_{m}$ are linear and $R(T_{1},\ldots ,T_{m})$
is obtained from $R(T^{*}_{1},\ldots ,T^{*}_{m})$ by identifying
variables simultaneously in all terms.

\end{definition}
    For instance, $F_{1}(v_{1},v_{3})=F_{2}(v_{2},v_{3},v_{4})$ is a
linearization of $F_{1}(v_{1},v_{1})=F_{2}(v_{2},v_{1},v_{2})$.

\medskip
    Given a class of structures $\K$, we denote 
    ${\Fi}(\K) = \{{\Fi}(\A)\  :  \A \in \K\}$ and 
    ${\Fp}(\K) = \{{\Fp}(\A)\  :   \A \in \K\}$.  
The variety generated by $\K$ is denoted by {\bf var}$(\K)$ .

\begin{corollary} (Partly from  Theorem  1 in \cite{GratzerLakser88})
\label{cor:identities}
Let $\V$ be a variety of structures.
Then the identities of {\bf var}$({\Fi}_{\p}(\V))$
and {\bf var}$({\Fi}(\V))$ are precisely those resulting
through identification of variables in linear identities of ${\V}$.
\end{corollary}

\begin{corollary} (Theorem   2 in \cite{GratzerWhitney84})
    For every variety $\V$ of structures of a finitary signature
the following conditions are equivalent:

\begin{enumerate}
\item $\V$ is closed under filter extensions.

\item $\V$ is closed under principal~filter extensions.

\item $\V$ is definable by a set of linear identities.
\end{enumerate}
\end{corollary}

\begin{corollary}
    Let $\A$ be a structure.  An atomic
formula $\varphi $ is an identity in ${\Fi}(\A)$ iff some 
linearization of $\varphi $ is an identity in $\A$.
\end{corollary}

\medskip
\begin{remark} 
If non-proper filters (containing the empty set) are
admitted then all notions introduced in the previous sections are seamlessly extended and all
results, except for Proposition \ref{1.5}, Theorem  \ref{5.1} and Corollary 
\ref{5.2}.2, remain, mutatis mutandis, true. In this case, the
principal~filter extension of a structure $\A$ is isomorphic to
the full power structure ${\pset}(\A)$ based on the set of 
{\em all} subsets of the underlying structure and Theorem  \ref {6.2} 
yields again a description of the identities in the filter extensions,
employing the corresponding results about ${\pset}(\A)$ from
\cite{GratzerWhitney84} and \cite{GratzerLakser88} which involve the additional
condition of ``regularity" on the terms occurring in the identities.
\end{remark}

%%%%%%%%%%%%%%%%%%%%%%
\medskip
The question of characterising the identities -- or, more generally, the first-order formulae -- preserved in ultrafilter extensions, is apparently much more challenging. It is generally open, seems mostly unexplored, except for \cite{Saveliev2011,SavelievShelah2019}, and is left to future studies. A closely related question is the one of preservation of \emph{modal formulae} -- equivalently, of modally definable properties of binary relational structures -- in the filter and ultrafilter extensions of such structures. For the case of ultrafilter extensions, this question has been studied  extensively in the context of model theory of modal logic and the best-known sufficient condition for such preservation is \emph{D-persistence} (cf. \cite[Section 7]{GorOtto06}).  In the more general case of arbitrary relational structures and polyadic modal languages, the largest currently identified syntactic class of polyadic modal formulae that are known to be D-persistent is the class of \emph{inductive formulae} \cite{Goranko:Vakarelov:2002}. Analogous studies of preservation of either modal or first-order formulae in power structures and in filter extensions are yet to be conducted and are left to future work, too. 

\subsection{Logical interpretations of structures}
\label{subsec:logic}

One application of the extensions of structures studied here is related to preservation of definability and decidability by means of suitable logical interpretations of structures. For technical convenience, in this subsection we assume that the basic functions in the structures are represented by their graphs and consider relational signatures only.

Here I only provide basic definitions and facts related to logical interpretations of structures. 
For further details, see e.g., \cite{Hodges93}. 

Given a formula $\phi$ of a signature $\sigma$ and a $\sigma$-structure $\B$, the \emph{interpretation 
of  $\phi$ in $\B$}  will be denoted by $\phi^{\B}$. When  $\phi$ is a FO formula of $k$ free individual variables, 
$\phi^{\B}$ is a $k$-ary relation in $\B$. Likewise, when $\phi$ is a MSO formula with $k$ free set variables, then $\phi^{\B}$ is a $k$-ary relation in $ {\pset}(\A)$. 

\begin{definition}[FO interpretation]
A  \defstyle{(1-dimensional) first-order (FO) interpretation} of structure $\A$ for some (relational) signature 
$\sigma_{\A}$ with domain $A$ in a structure $\B$ for a signature $\sigma_{\B}$
consists of a tuple of formulae in the FO language $L(\sigma_{\B})$ for $\sigma_{\B}$, as follows:  
\begin{itemize}

\item[(i)]  
a \defstyle{domain formula} $\Delta(x)$, 

\item[(ii)]  \defstyle{relation formulae} $\phi_{i}(x_1, \ldots , x_n)$, 
for each basic relation $R_i$ of $\A$, 

\item[(iii)]  
an \defstyle{equality formula} $\epsilon(x,y)$ 
\end{itemize}
 and a surjective \defstyle{interpretation map} $\mu:\Delta^{\B}
\rightarrow A$, such that:

\begin{enumerate}

\item $(\Delta^{\B};(\phi_i^{\B}))$ is a $\sigma_{\A}$-structure,

\item $\epsilon^{\B}$ is a congruence on this structure, and

\item $\!\mu$ induces an isomorphism between the quotient structure
\!$(\Delta^{\B};(\phi_i^{\B})) / \epsilon^{\B}$ and $\A$.
\end{enumerate}
\end{definition}

If  there is such a FO interpretation, we say that 
\defstyle{$\A$ is FO-interpretable in $\B$}  and denote that by 
{$\A\leq_{\mathsf{FO}}\B$}.
Basic results about FO interpretations (cf. e.g. \cite{Hodges93})  
are transfer of definability and, consequently, transfer of decidability, in the sense that  if $\A\leq_{\mathsf{FO}}\B$ and $\B$ has a decidable FO-theory,  
then $\A$ has a decidable FO-theory, too.

%%%%%%%%%%%%%%%%%%%%%%%%%%%%%%%%%
%%%%%%%%%%%%%%%%%%%%%%%%%%%%%%%%%
\medskip
\defstyle{Monadic second-order (MSO) interpretations}  \cite{Courcelle1994Transductions,CourcelleEngelfriet2012}  are defined just like FO-interpretations, but
the interpreting formulae are in the MSO language for the structure $\B$, though still involving only individual free variables.  
We denote MSO interpretability of $\A$ into $\B$ by
{$\A\leq_{\mathsf{MSO}}\B$}.
Like for FO interpretations, if $\A\leq_{\mathsf{MSO}}\B$ and $\B$ has a decidable MSO-theory,  
then $\A$ has a decidable MSO-theory, too.

\medskip
%%%%%%%%%%%%%%%%%%%%%%%%%%%%%%%%%
%%%%%%%%%%%%%%%%%%%%%%%%%%%%%%%%%
Thus, FO and MSO interpretations map elements of the target (interpreting) structure to elements of the source (interpreted) structure. In what follows, we will also be interested in \defstyle{set interpretations}, that map sets in the target structure to elements in the interpreted structure, thus representing elements of the latter structure by sets in the former one. 

\begin{definition}[MSO sets interpretations \cite{CoLo2007}]
A \defstyle{(MSO) sets interpretation} of structure $\A$ of a relational signature $\sigma_{\A}$ with a domain $A$
in a structure $\B$ for a signature $\sigma_{\B}$ consists of a tuple of 
formulae in the MSO language 
for $\sigma_{\B}$, as follows, where 
$X,Y, X_1,\ldots,X_n$ are set variables. 

\begin{itemize}
\item[(i)] 
a  \defstyle{domain formula} $\Delta(X)$,

\item[(ii)] 
 \defstyle{relation formulae} $\Phi_{i}(X_1,\ldots,X_n)$, one for each
basic $n$-ary relation $R_i$ of $\A$, 

\item[(iii)] 
 an \defstyle{equality formula} $\epsilon(X,Y)$,
\end{itemize}
 and a surjective \defstyle{interpretation map} $\mu: \Delta^{\B}
\rightarrow A$, so that:

\begin{enumerate}

\item 
$(\Delta^{{\pset}(\B)};(\Phi_i^{\B}))$ is a $\sigma_{\A}$-structure, 

\item $\epsilon^{\B}$ is a congruence on this structure, and

\item $\mu$ induces an isomorphism from $(\Delta^{\B};(\Phi_i^{\B})) / \epsilon^{\B}$ to $\A$.
\end{enumerate}
\end{definition}

We denote MSO sets interpretability of $\A$ in $\B$ by {$\A\leq_{\mathsf{S-MSO}}\B$}.

When the MSO set interpretation formulae range on \emph{finite sets} only, the interpretation is called 
\defstyle{finite set interpretation}.

%%%%%%%%%%%%%%%%%%%%%%%%%%%%%%%%%
%%%%%%%%%%%%%%%%%%%%%%%%%%%%%%%%%

\subsubsection{Transfer of definability by interpretations}
Let L be FO or MSO and $\A\leq_{\mathsf{L}}\B$ with an interpretation map
$\mu$.
Then, for every L-formula $\phi(x_1,\ldots,x_k)$ for $\A$, there is a
L-formula $\phi_{\mu}(x_1,\ldots,x_k)$ for $\B$, such that for all
$b_1, \ldots, b_k \in \Delta^{\B}$,
\[
{\A \models \phi(\mu(b_1),\ldots,\mu(b_k))} \mbox{ if and only
if } {\B \models \phi_{\mu}(b_1,\ldots,b_k).}
\]

The following analogous result for sets interpretations is proved by a routine structural induction on  FO-formulae.

\begin{proposition}[Definability transfer for MSO sets interpretations] 
Let
$\A\leq_{\mathsf{S-MSO}}\B$ with an interpretation map $\mu$. Then for
every FO-formula $\phi(x_1,\ldots,x_k)$ of $\A$, there is a
MSO-formula $\phi_{\mu}(X_1,\ldots,X_k)$ of $\B$, so that for every
tuple of sets $B_1, \ldots, B_k \in \Delta^{\B}$:
\[
\A \models \phi(\mu(B_1),\ldots,\mu(B_k)) \mbox{ if and only if } \B \models \phi_{\mu}(B_1,\ldots,B_k).
\]
\end{proposition}

\begin{corollary}[From MSO decidability to FO decidability, I ] 
For any structures $\A,\B$, if $\A\leq_{\mathsf{S-MSO}}\B$ and  $\B$ has a decidable MSO-theory, then $\A$ has decidable FO-theory. 
\end{corollary}

%%%%%%%%%%%%%%%%%%%%%%%%%%%%%%%%%
%%%%%%%%%%%%%%%%%%%%%%%%%%%%%%%%%
\subsubsection{Extensions and logical interpretations}

MSO formulae in a given structure that do not involve membership atoms $x \in X$ can also be regarded as first-order formulae in its power structure and vice versa, which implies the following result. 

\begin{proposition}
\label{prop:interpretations1}
Given structures $\A,\B$, 
if $\A\leq_{\mathsf{FO}}{\pset}(\B)$
then 
 $\A\leq_{\mathsf{S-MSO}}\B$.

In particular, ${\pset}(\B)$ is sets interpretable in $\B$.
\end{proposition}

For the converse implication in Proposition \ref{prop:interpretations1} to hold, too, we need to enrich the signature of the power structure ${\pset}(\A)$ with the boolean operations on its elements. I call the result \defstyle{the Boolean power-extension of $\A$} and denote it by ${\pset}^B(\A)$.   
Using the FO language for ${\pset}^B(\A)$ one can easily express the properties of an element of 
${\pset}^B(\A)$ to be the empty set, or a singleton, etc., and also inclusions between elements of 
${\pset}^B(\A)$, and thus eventually restore the full MSO on $\A$ there. Thus, we have the following.

\begin{corollary}[From MSO decidability to FO decidability, II] 
\label{cor:MSOtoFO}
If $\A$ has a decidable MSO theory then ${\pset}^B(\A)$  has a decidable FO theory.
\end{corollary}

\begin{proposition}
\label{prop:interpretations1c}
Given structures $\A,\B$, 
$\A\leq_{\mathsf{S-MSO}}\B$  
iff  
$\A\leq_{\mathsf{FO}}{\pset}^B(\B)$
\end{proposition}

\begin{proposition}
\label{prop:interpretations2}
For every structure $\A$, its filter extension ${\Fi}(\A)$ 
and its ultrafilter extension ${\U}(A)$ 
are sets interpretable in 
${\pset}^B(\A)$.
\end{proposition}

\begin{proof}
The claim follows from the observation that a filter in $\A$ is a set of sets which is MSO definable in 
${\pset}^B(\A)$. Then, ultrafilters are definable there, too. 
\end{proof}

\begin{corollary}[From MSO decidability to FO decidability,  III] 
\label{cor:interpretations}
 If ${\pset}^B(\A)$ has a decidable MSO theory then ${\Fi}(\A)$  and ${\U}(A)$ have decidable FO theories.
\end{corollary}

\medskip
%%%%%%%%%%%%%%%%%%%%%%%%%%%%%%%%%
%%%%%%%%%%%%%%%%%%%%%%%%%%%%%%%%%
\subsubsection{On the Boolean power-extension of $\one$ and automatic structures}
~ 

Here I only sketch one sample application related to interpretations.  
Consider the structure $\one$ of natural numbers with the successor function.  The MSO theory of $\one$ is well-known to be decidable (B\"uchi theorem, cf. e.g., \cite{BlGr04}). Then, by Corollary \ref{cor:MSOtoFO}, ${\pset}^B(\one)$ has a decidable FO theory (which can also be shown by direct translation of FO of ${\pset}^B(\one)$ into MSO of $\one$).   
Next, note that by Proposition \ref{prop:interpretations1c} every MSO sets interpretation in $\langle\N,s\rangle$ can be transformed (in fact, translated effectively)  
into an FO interpretation in ${\pset}^B(\one)$. 

A structure is called \defstyle{automatic} \cite{BlGr04} if its domain and signature functions and relations can be represented by (synchronous) finite word-automata. 
As shown in  \cite{BlGr04}, the infinite binary tree $\mathcal{T}^2 = \langle \{0,1\}^{*}, \suc_l,\suc_r, \prefeq, \el  \rangle$, where $\suc_l$ and $\suc_r$ are the left and right successor functions, the prefix relation between nodes, 
and the relation between two nodes to be on the same level 
is not only automatic but is moreover a \emph{universal automatic structure} in the sense that every automatic structure is FO interpretable in $\mathcal{T}^2$.  
Colcombet and L\"oding showed in \cite{CoLo2007} that $\mathcal{T}^2$ is finite sets interpretable in $\one$. Since finiteness of sets is MSO definable in $\one$, their argument implies that $\mathcal{T}^2$, hence every automatic structure is also sets interpretable in $\one$. 

The above observations together with Proposition \ref{prop:interpretations1c} imply  the following. 

\begin{corollary} 
 If a structure $\A$ is automatic then $\A\leq_{\mathsf{FO}}{\pset}^B(\one)$.
\end{corollary}
Note that, being uncountable, ${\pset}^B(\one)$ is not an automatic structure itself. Yet, it is \emph{$\omega$-automatic} \cite{BlGr04}.

Technical details on the claims above and further results relating the extensions of structures studied 
here with interpretations and transfer of definability and decidability will be presented in a follow-up future work.

%%%%%%%%%%%%%%%%%%
\section{Concluding remarks}
\label{sec:concluding}

The main contribution of this paper is the development of the basic universal~algebraic theory of filter and ultrafilter extensions of structures of any finitary signature. 
There are several directions for further exploration of these constructions, as well as of the various 
constructions of power-extensions of structures mentioned here.  I will only mention three such directions. 

\medskip
(1) While several applications have been discussed in the literature for power structures  (cf. \cite{Bri93} and \cite{gold:vari89}) and for ultrafilter extensions of Kripke frames (cf.  \cite{Ben79Canonical,GorOtto06}), such important applications that would convincingly motivate the further study of filter and ultrafilter extensions of arbitrary structures are yet to be identified and explored. Such applications may be found e.g., in the context of the related research on team semantics, inquisitive semantics and various  set liftings, mentioned in the introduction.  

\medskip
(2) 
Special cases of MSO interpretations and sets interpretations, explored in \cite{CoLo2007}, are respectively WMSO and finite sets interpretations, where the set variables in the interpretation formulae range over \emph{finite sets}. These motivate the study of the ``finite set power-extension" of a given structure $\A$, as a well-defined substructure of $ {\pset}(\A)$ in which 
$\A$ naturally embeds. 

Another natural variation of the power construction, worth exploring further, is the Boolean power-extension ${\pset}^B(\A)$ described in Section \ref{subsec:logic}.    

\medskip
(3) 
The study of the logical properties of the extensions studied here, including preservation results and characterisation of their identities, universal properties, all first-order properties, as well as modally-definable properties, relativised to those of the underlying structure, in the spirit of the results in Section \ref{sec:ident}, is a challenge worth taking. 
Some currently open questions of such study are mentioned at the end of Section \ref{subsec:ident}. Many more open questions arise regarding the logical properties of these extensions in relation to other structures related to them by means of suitable interpretations, or other logic-related operations.

\section{Acknowledgements} I thank Denis Saveliev for insightful and helpful comments on ultrafilter extensions of structures, in particular relating the work presented here with his work and that of others, partly summarised in Section \ref{subsec:related}. 
I also thank Katalin Bimbo for some comments and corrections on the submitted version of this paper. 
Lastly, I acknowledge the helpful use of Claude and ChatGPT in proofreading in detail a pre-final version and identifying a number of typos and other small glitches, as well as some issues, the resolution of which definitely improved the final version.

%\bibliographystyle{plain}
%%\bibliography-style{amsalpha}
%\bibliography{UltrafilterExtensions}

\begin{thebibliography}{10}

\bibitem{BeS69}
S.~Bell and A.~Slomson, editors.
\newblock {\em Models and ultraproducts, an introduction}.
\newblock North-Holland, Amsterdam, 1981.

\bibitem{BlGr04}
A.~Blumensath and E.~Gr{\"a}del.
\newblock Finite presentations of infinite structures: Automata and
  interpretations.
\newblock {\em Theory of Computing Systems}, 37:641 -- 674, 2004.

\bibitem{Bri93}
C.~Brink.
\newblock Power structures.
\newblock {\em Algebra Universalis}, 30:177--216, 1993.

\bibitem{BuS81}
S.~Burris and H.P. Sankappanavar.
\newblock {\em A Course in Universal Algebra}.
\newblock Graduate Texts in mathematics. Springer Verlag, New York, 1981.

\bibitem{Ciardelli:18book}
I.~Ciardelli, J.~Groenendijk, and F.~Roelofsen.
\newblock {\em {Inquisitive Semantics}}.
\newblock Oxford University Press, 2018.

\bibitem{CoLo2007}
T.~Colcombet and C.~L{\"{o}}ding.
\newblock Transforming structures by set interpretations.
\newblock {\em Log. Methods Comput. Sci.}, 3(2), 2007.

\bibitem{Courcelle1994Transductions}
B.~Courcelle.
\newblock Monadic second-order definable graph transductions: a survey.
\newblock {\em Theoretical Computer Science}, 126(1):53--75, 1994.

\bibitem{CourcelleEngelfriet2012}
B.~Courcelle and J.~Engelfriet.
\newblock {\em Graph Structure and Monadic Second-Order Logic: A
  Language-Theoretic Approach}, volume 138 of {\em Encyclopedia of Mathematics
  and its Applications}.
\newblock Cambridge University Press, 2012.

\bibitem{Ekl77}
P.~Eklof.
\newblock Theory of ultraproducts for algebraists.
\newblock In J.~Barwise, editor, {\em Handbook of mathematical logic}, pages
  105--138. Springer, 1982.

\bibitem{Eng77}
R.~Engelking.
\newblock {\em General Topology}.
\newblock Heldermann, 1989.

\bibitem{Fin75}
K.~Fine.
\newblock Some connections between elementary and modal logic.
\newblock In S.~Kanger, editor, {\em Proceedings of the Third Scandinavian
  Logic Symposium. Uppsala 1973.}, pages 15--31. North-Holland, Amsterdam,
  1975.

\bibitem{Gautam57}
N.D. Gautam.
\newblock The validity of equations of complex algebras.
\newblock {\em Arch.\ math.\ Logik}, 3:117--124, 1957.

\bibitem{GehrkeHardingVenema2005}
M.~Gehrke, J.~Harding, and Y.~Venema.
\newblock {MacNeille} completions and canonical extensions.
\newblock {\em Trans. of the American Mathematical Society}, 358:573--590,
  2005.

\bibitem{GehrkeP08}
M.~Gehrke and H.~A. Priestley.
\newblock Canonical extensions and completions of posets and lattices.
\newblock {\em Reports Math. Log.}, 43:133--152, 2008.


\bibitem{GoldblattThomason74}
R.~Goldblatt and S.~Thomason.
\newblock Axiomatic classes in propositional modal logic.
\newblock In J.~Crossley, editor, {\em Algebra and Logic}, pages 163--173.
  Springer, 1974.

\bibitem{Gol76}
R.~Goldblatt.
\newblock Metamathematics of modal logic {I}.
\newblock {\em Reports on Mathematical Logic}, 6:41--78, 1976.

\bibitem{gold:vari89}
R. Goldblatt.
\newblock Varieties of complex algebras.
\newblock {\em Annals of Pure and Applied Logic}, 44(3):173--241, 1989.

\bibitem{Goldblatt1995}
R.~Goldblatt.
\newblock Elementary generation and canonicity for varieties of boolean
  algebras with operators.
\newblock {\em algebra universalis}, 34(4):551--607, Dec 1995.

\bibitem{Gor90}
V.~Goranko.
\newblock Modal definability in enriched languages.
\newblock {\em Notre Dame Journal of Formal Logic}, 31:81--105, 1990.

\bibitem{Gor07}
V.~Goranko.
\newblock Filter and ultrafilter extensions of structures: Universal-algebraic
  aspects.
\newblock Technical report, University of the Witwatersrand, 2007.

\bibitem{GorOtto06}
V.~Goranko and M.~Otto.
\newblock Model theory of modal logic.
\newblock In Patrick~Blackburn et~al., editor, {\em Handbook of Modal Logic},
  chapter~5, pages 249--329. Elsevier B. V., 2007.

\bibitem{GorVak:hype99}
V.~Goranko and D.~Vakarelov.
\newblock Hyperboolean algebras and hyperboolean modal logic.
\newblock {\em Journal of Applied Non-Classical Logics}, 9(2--3):345--368,
  1999.

\bibitem{Goranko:Vakarelov:2002}
V.~Goranko and D.~Vakarelov.
\newblock Sahlqvist formulas unleashed in polyadic modal languages.
\newblock In F.~Wolter, H.~Wansing, M.~de~Rijke, and M.~Zakharyaschev, editors,
  {\em Advances in Modal Logic}, volume~3, pages 221--240, Singapore, 2002.
  World Scientific.

\bibitem{Gra88}
G.~Graetzer.
\newblock {\em Universal Algebra}.
\newblock Van Nostrand, Princeton, 1988.

\bibitem{GratzerLakser88}
G.~Gr\"atzer and H.~Lakser.
\newblock Identities for globals (complex algebras) of algebras.
\newblock {\em Colloquium Mathematicum}, LVI:19--29, 1988.

\bibitem{GratzerWhitney84}
G.~Gr\"atzer and S.~Whitney.
\newblock Infinitary varieties of structures closed under formation of complex
  structures.
\newblock {\em Colloquium Mathematicum}, XLVIII:1--5, 1984.

\bibitem{HindmanStrauss+2012}
Neil Hindman and Dona Strauss.
\newblock {\em Algebra in the Stone-Cech Compactification. Theory and
  Applications}.
\newblock De Gruyter, Berlin, Boston, 2012.

\bibitem{Hodges93}
W.~Hodges.
\newblock {\em Model Theory}.
\newblock Cambridge University Press, Cambridge, 1993.

\bibitem{Hodges97}
W.~Hodges.
\newblock Compositional semantics for a language of imperfect information.
\newblock {\em Logic Journal of the IGPL}, 5(4):539--563, 1997.

\bibitem{JoT51}
B.~J\'onnson and A.~Tarski.
\newblock Boolean algebras with operators, {I}.
\newblock {\em American Journal of Mathematics}, 73:891--939, 1951.

\bibitem{MacNeille}
H.~MacNeille.
\newblock Partially ordered sets.
\newblock {\em Trans. Amer. Math. Soc.}, 42:416--460, 1937.

\bibitem{Mal70}
A.~Mal'cev.
\newblock {\em Algebraic systems (in Russian)}.
\newblock Nauka, Moscow, 1970.

\bibitem{PoliakovSaveliev2021}
N.~L. Poliakov and D.~I. Saveliev.
\newblock On ultrafilter extensions of first-order models and ultrafilter
  interpretations.
\newblock {\em Archive for Mathematical Logic}, 60(5):625--681, Jul 2021.

\bibitem{PoliakovSaveliev2025Generalizations}
N.~L. Poliakov and D.~I. Saveliev.
\newblock Generalizations of the {Rudin--Keisler} preorder and their
  model-theoretic applications.
\newblock {\em Bulletin of L.N. Gumilyov Eurasian National University.
  Mathematics, Computer Science, Mechanics Series}, 151(2):6--11, 2025.

\bibitem{Polyakov2025Combinatorial}
N.~L. Polyakov.
\newblock On a combinatorial application of ultrafilter theory: a new
  construction of triangle-free graphs with arbitrarily large chromatic number.
\newblock {\em Doklady Mathematics}, 111:126--133, 2025.

\bibitem{Saveliev2011}
D.~I. Saveliev.
\newblock Ultrafilter extensions of models.
\newblock In Mohua Banerjee and Anil Seth, editors, {\em Logic and Its
  Applications}, pages 162--177, Berlin, Heidelberg, 2011. Springer.

\bibitem{Saveliev2012Ultrafilter}
D.~I. Saveliev.
\newblock On ultrafilter extensions of models.
\newblock In S.~et~al Friedman, editor, {\em The Infinity Project Proceedings},
  volume~11 of {\em CRMS}, pages 599--616. Centre de Recerca Matem{\`a}tica,
  Barcelona, 2012.

\bibitem{Saveliev2015Ultrafilter}
D.~I. Saveliev.
\newblock Ultrafilter extensions of linearly ordered sets.
\newblock {\em Order}, 32(1):29--41, 2015.

\bibitem{Saveliev2020}
D.~I. Saveliev.
\newblock On two types of ultrafilter extensions of binary relations.
\newblock ar{X}iv preprint https://arxiv.org/abs/2001.02456, 2020.

\bibitem{SavelievShelah2019}
D.~I. Saveliev and S.~Shelah.
\newblock Ultrafilter extensions do not preserve elementary equivalence.
\newblock {\em Mathematical Logic Quarterly}, 65(4):511--516, 2019.

\bibitem{shafaat1974varieties}
A.~Shafaat.
\newblock On varieties closed under the construction of power algebras.
\newblock {\em Bulletin of the Australian Mathematical Society},
  11(2):213--218, 1974.

\bibitem{Vaananen2007}
J.~V{\"a\"a}n{\"a}nen.
\newblock {\em Dependence logic)}.
\newblock Cambridge University Press, Cambridge, 2007.

\bibitem{Ben79Canonical}
J.~{van Benthem}.
\newblock Canonical modal logics and ultrafilter extensions.
\newblock {\em Journal of Symbolic Logic}, 44:1--8, 1970.

\bibitem{Ben84}
J.~{van Benthem}.
\newblock Correspondence theory.
\newblock In D.~Gabbay and F.~Guenthner, editors, {\em Handbook of
  Philosophical Logic, vol. 2}, pages 167--247, Dordrecht, 1984. Reidel.

\bibitem{VanBenthem2024}
J.~{van Benthem}.
\newblock Relational patterns, partiality, and set lifting in modal semantics.
\newblock In Yale Weiss and Romina Birman, editors, {\em Saul Kripke on Modal
  Logic}, pages 93--119. Springer Verlag, 2024.

\end{thebibliography}

\end{document}